\documentclass[11pt]{article}

\usepackage[a4paper,margin=1.15in]{geometry}
\usepackage{amsmath,amssymb,amsthm,mathtools}
\usepackage{booktabs}
\usepackage{tikz}
\definecolor{deep}{HTML}{143A54}
\definecolor{sea}{HTML}{006D67}
\definecolor{rust}{HTML}{AC441B}
\usepackage{microtype}
\usepackage{cite}
\usepackage[hidelinks]{hyperref}

\newtheorem{theorem}{Theorem}[section]
\newtheorem{lemma}[theorem]{Lemma}
\newtheorem{corollary}[theorem]{Corollary}
\newtheorem{proposition}[theorem]{Proposition}
\newtheorem*{conjecture}{Conjecture}
\theoremstyle{remark}
\newtheorem{remark}[theorem]{Remark}

\newtheorem{example}[theorem]{Example}
\newcommand{\R}{\mathbb R}
\newcommand{\C}{\mathbb C}
\newcommand{\D}{\mathbb D}
\newcommand{\T}{\mathbb T}
\newcommand{\E}{\mathbb E}
\newcommand{\SH}{\mathcal S_H}
\newcommand{\SHz}{\mathcal S_H^0}
\newcommand{\dd}{\mathrm{d}}
\DeclareMathOperator{\Var}{Var}
\DeclareMathOperator{\dist}{dist}
\newcommand{\I}{\mathcal I}
\newcommand{\K}{\mathcal K}
\newcommand{\HH}{\mathcal H}
\newcommand{\ol}{\overline}
\newcommand{\re}{\operatorname{Re}}
\newcommand{\im}{\operatorname{Im}}
\newcommand{\Prob}{\mathbb P}
\newcommand{\sone}{s_1}
\newcommand{\RP}{\Pi}
\allowdisplaybreaks[1]
\hypersetup{pdftitle={A proof of the Clunie\unichar{8211}Sheil-Small conjecture |a\unichar{8322}| \unichar{8804} 5/2 for normalized univalent harmonic maps},
pdfauthor={Deguang Zhong}}

\title{\bfseries\boldmath A proof of the Clunie--Sheil-Small conjecture
\(\lvert a_2\rvert\le5/2\) for normalized univalent harmonic maps}

\author{
Deguang Zhong\\[0.35em]
\small Institute of Applied Mathematics, Shenzhen Polytechnic University,
\small Shenzhen 518055, China\\
\small \href{mailto:huachengzhon@163.com}{\texttt{Email:huachengzhon@163.com}}
}
\date{}

\begin{document}
\maketitle

\begin{abstract}
In this paper, we prove the sharp bound \(|a_2|\le 5/2\) conjectured by Clunie and Sheil-Small for sense-preserving univalent harmonic mappings
\(f=h+\overline g\) of the unit disk normalized by \(h(z)=z+a_2z^2+\cdots\) and \(g(0)=g'(0)=0\). The equality holds precisely for the normalized rotations of the
harmonic Koebe mapping.  As applications, we also obtain the sharp distortion and growth estimates, the covering
radius \(1/6\) and the radius of convexity \(3-\sqrt8\).
\end{abstract}



\section{Introduction}\label{sec1}

In 1916, Bieberbach \cite{B1916} proved that the second coefficient
of a univalent analytic function
\(h(z)=z+\sum_{n\ge2}a_nz^n\) in the unit disk \(\D\) satisfies
\(|a_2|\le2\). He also conjectured that \(|a_n|\le n\) for every
\(n\ge2\), with equality for the Koebe function \(z/(1-z)^2\)
and its normalized rotations. De Branges \cite{dB1985}
proved the conjecture in 1984. That same year Clunie and Sheil-Small
\cite[Section~7.2]{CSS1984} proposed coefficient bounds for
normalized univalent harmonic mappings. In this paper, we determine the sharp
bound for the second analytic coefficient and all cases of equality.

In order to state the main results. We first briefly recall some related concepts. Throughout this paper, we write \(\T=\partial\D\).  From \cite{D2004} we see that every complex-valued harmonic mapping of
\(\D\) has a unique representation \(f=h+\overline g\) with \(h,g\)
analytic and \(g(0)=0\). Following \cite{CSS1984}, let \(\SH\)
denote the family of sense-preserving univalent harmonic mappings
of \(\D\) normalized by
\begin{equation}\label{eq1a}
 h(z)=z+\sum_{n=2}^\infty a_nz^n,\;\;\;
 g(z)=\sum_{n=1}^\infty b_nz^n .
\end{equation}
We put \(a_1=1\) and \(\SHz=\{f\in\SH:b_1=0\}\).
By Lewy's theorem \cite{L1936}, the Jacobian
\(J_f=|h'|^2-|g'|^2\) is positive. Hence, the dilatation
\(\omega=g'/h'\) is an analytic self-map of \(\D\).

\begin{conjecture}[Clunie and Sheil-Small, individual coefficients]
For every \(f=h+\overline g\in\SHz\) and every \(n\ge2\),
\[
 |a_n|\le \frac{(n+1)(2n+1)}6,\qquad
 |b_n|\le \frac{(n-1)(2n-1)}6 .
\]
\end{conjecture}

In their original formulation \cite[Section~7.2]{CSS1984},
Clunie and Sheil-Small paired the bound on \(|b_n|\) with the
difference estimate $\bigl||a_n|-|b_n|\bigr|\leq n .$
These two estimates would give
\(|a_n|\le n+|b_n|\le(n+1)(2n+1)/6\).
All three inequalities appear in \cite[Conjecture~A]{PK2015}.
Das \cite[Theorem~1.1 and Appendix~A]{Das2026} gives an
example satisfying both individual bounds for every \(n\ge2\), but
violating the difference bound for all sufficiently large \(n\). For \(f\in\SHz\), Schwarz's lemma gives
\[
 |\omega(z)|\le |z|,\qquad 2|b_2|=|\omega'(0)|\le1 .
\]
The analytic part \(h\) need not be univalent, so Bieberbach's
theorem alone gives no estimate for \(a_2\). We answer the question
posed in \cite[Problem~3.2(a)]{BL2010}.

\begin{theorem}\label{thm1}
Every \(f=h+\overline g\in\SHz\) satisfies
\[
                         |a_2|\le5/2.
\]
The constant is sharp.
\end{theorem}

\medskip
The following well-known example  \cite[Example~5.4]{CSS1984}  shows that the equality case in Theorem \ref{thm1} can be attained. Here we give the details . 
\begin{example}
The harmonic Koebe mapping \(\mathcal{K}=h_{\mathcal{K}}+\overline{g_{\mathcal{K}}}\) of Clunie
and Sheil-Small \cite[Example~5.4]{CSS1984} is determined by
\[
 h_{\mathcal{K}}-g_{\mathcal{K}}=\frac{z}{(1-z)^2},\qquad g_{\mathcal{K}}'=zh_{\mathcal{K}}',\qquad
 h_{\mathcal{K}}(0)=g_{\mathcal{K}}(0)=0 .
\]
Since \(h_{\mathcal{K}}'=(1+z)/(1-z)^4\), expansion gives
\[
 a_n(\mathcal{K})=\frac{(n+1)(2n+1)}6,\qquad
 b_n(\mathcal{K})=\frac{(n-1)(2n-1)}6\qquad(n\ge1).
\]
In particular, \(a_2(\mathcal{K})=5/2\) and \(b_2(\mathcal{K})=1/2\).
To see the geometry of \(\mathcal{K}\), put \(W=(1+z)/(1-z)=x+iy\).
Then \(x>0\), \(h_{\mathcal{K}}-g_{\mathcal{K}}=(W^2-1)/4\) and \(h_{\mathcal{K}}+g_{\mathcal{K}}=(W^3-1)/6\).
It follows that
\begin{equation}\label{eq1b}
 \mathcal{K}(z)=\frac{x^3-3xy^2-1}{6}+i\frac{xy}{2}.
\end{equation}
On the level \(\im (\mathcal{K})=v\), the real part is
\((x^3-12v^2/x-1)/6\). As \(x\) increases from zero to infinity,
this expression increases strictly from \(-\infty\) to \(+\infty\)
if \(v\ne0\), and from \(-1/6\) to \(+\infty\) if \(v=0\).
Thus, \(\mathcal{K}\in\SHz\) and \(\mathcal{K}(\D)=\C\setminus(-\infty,-1/6]\).
\end{example}
In the following discussion, we denote \(\mathcal{K}_\theta(z)=e^{-i\theta}\mathcal{K}(e^{i\theta}z)\). We have the following result.

\begin{corollary}\label{thm2}
For \(f\in\SHz\), equality \(|a_2|=5/2\) holds if and only if
\(f=\mathcal{K}_\theta\) for some \(\theta\in\R\).
\end{corollary}

Actually, we also prove the following quantitative estimate
\begin{equation}\label{eq1c}
              2\re a_2+\frac{1}{10}|1-2b_2|^2\le5 .
\end{equation}
Here, we do not assert the best constant in \eqref{eq1c}. We use \eqref{eq1c} to deduce Corollary \ref{thm2}. The outline of this proof is as follows: Under \(f(z)\mapsto e^{-i\theta}f(e^{i\theta}z)\) the coefficients
\(a_2,b_2\) acquire factors \(e^{i\theta},e^{3i\theta}\),
respectively. We can therefore normalize an equality case by
\(a_2=5/2\). Estimate \eqref{eq1c} then forces \(2b_2=1\), and
Schwarz's lemma gives \(g'=zh'\). To identify \(h'\), we perturb
the coefficient functional by a single value of \(h'\).
In Section~\ref{sec7}, it will be explained why this determines every extremal.

\subsection{Some geometric consequences}

The coefficient estimate at the origin
also controls the differential at every point of the disk.
Indeed, for \(f\in\SH\) and \(\zeta\in\D\), precomposition with
\(u\mapsto(\zeta+u)/(1+\bar\zeta u)\), followed by the affine
normalization \eqref{eq8b} below, gives a member of \(\SHz\) with second
analytic coefficient
\[
       \frac{1-|\zeta|^2}{2}\,(\log J_f)_z(\zeta)-\bar\zeta .
\]
Here \(\partial_z=(\partial_x-i\partial_y)/2\) and
\(\partial_{\bar z}=(\partial_x+i\partial_y)/2\) are the formal derivatives.
Theorem~\ref{thm1} bounds this expression in modulus by \(5/2\).
Radial integration gives the sharp distortion and growth estimates
in Corollary~\ref{cor3}. In particular, if \(f\in\SHz\),
\(r=|z|\) and \(s=(1+r)/(1-r)\), then
\[
 \frac{s^{-3}}{1-r^2}\le |h'(z)|-|g'(z)|
 \le |h'(z)|+|g'(z)|\le \frac{s^3}{1-r^2},\;\;\;
 \frac{1-s^{-3}}6\le |f(z)|\le\frac{s^3-1}6 .
\]
The lower growth bound tends to \(1/6\) as \(r\uparrow1\).
This is the distance from the origin to the tip of the slit in
\eqref{eq1b}. Writing \(d_f(0)=\dist(0,\partial f(\D))\), we obtain
the sharp covering theorem sought in \cite[Section~7.3]{CSS1984}
and \cite[Problem~3.2(d)]{BL2010}.

\begin{corollary}\label{thm3}
Every \(f\in\SHz\) covers the disk \(|w|<1/6\).
Moreover, \(d_f(0)=1/6\) if and only if \(f=\mathcal{K}_\theta\) for
some \(\theta\in\R\).
\end{corollary}

The same change of base point controls the turning of the tangent
to \(f(r\T)\). The bounds \(5/2\) and \(1/2\) for the two second
coefficients $a_2$, $b_2$ lead to the quadratic \(1-6r+r^2\), whose smaller
root gives the radius of convexity asked for by Sheil-Small
\cite[Problem~3.3(a)]{BL2010}.

\begin{corollary}\label{thm4}
Both \(\SHz\) and \(\SH\) have radius of convexity
\(3-\sqrt8\). For every \(f\in\SH\), the domain \(f(r\D)\) is
convex for \(0<r\le3-\sqrt8\). For every \(3-\sqrt8<r<1\),
the domain \(\mathcal{K}(r\D)\) is nonconvex.
\end{corollary}

\begin{remark}\label{rem1}
The Koebe radius of a family is the infimum of \(d_f(0)\) over
that family. The inner mapping radius in \cite[Section~7.4]{CSS1984}
is \(|\phi'(0)|\), where \(\phi\) maps \(\D\) conformally onto
\(f(\D)\) and \(\phi(0)=0\). For \(\mathcal{K}\), the map
\(\phi(z)=2z/(3(1-z)^2)\) illustrates the distinction. Its derivative
at zero is \(2/3\), whereas \(d_{\mathcal{K}}(0)=1/6\).
\end{remark}

\subsection{Some related work on Clunie and Sheil-Small conjecture}

Clunie and Sheil-Small \cite[Theorem~2.3]{CSS1984} proved that
\(\SHz\) is compact for locally uniform convergence. In particular,
\(|a_2|\) attains a maximum on \(\SHz\). Their initial bound was
improved by Sheil-Small \cite{SS1990} and by Duren
\cite[Section~6.3]{D2004}, who obtained \(|a_2|<49\).
Abu Muhanna, Ali and Ponnusamy \cite{AAP2019} obtained
\(|a_2|\le20.9197\) by a spherical metric argument. Table~\ref{tab:history} summarizes these estimates.

\begin{table}[!htbp]
\centering
\caption{Bounds for the second analytic coefficient in \(\SHz\) and its subclasses.}
\label{tab:history}
\vspace{.55em}
\footnotesize
\setlength{\tabcolsep}{4.0pt}
\renewcommand{\arraystretch}{1.29}
\begin{tabular*}{\linewidth}{@{\extracolsep{\fill}}lll@{}}
\toprule
Result & Class or hypothesis & Bound on \(|a_2|\)\\
\midrule
Clunie and Sheil-Small \cite[(4.1.5)]{CSS1984} (1984) & All of \(\SHz\) & \(<12\,172\)\\
Clunie and Sheil-Small \cite[Thm.~6.4]{CSS1984} (1984) & Typically real & \(\le 5/2\)\\
Clunie and Sheil-Small \cite[Sec.~7.2]{CSS1984} (1984) & Starlike about the origin & \(\le 5/2\)\\
Clunie and Sheil-Small \cite[Sec.~7.2]{CSS1984} (1984) & Convex in one direction & \(\le 5/2\)\\
Sheil-Small \cite{SS1990} (1990) & All of \(\SHz\) & \(<57\)\\
Wang, Liang and Zhang \cite{WLZ2001} (2001) & Close-to-convex & \(\le 5/2\)\\
Duren \cite[$\mathsection$6.3]{D2004} (2004) & All of \(\SHz\) & \(<49\)\\
Ponnusamy and Sairam Kaliraj \cite{PK2015} (2015) & \(h+\epsilon g\) univalent for some \(\epsilon\in\T\) & \(\le 5/2\)\\
Abu Muhanna, Ali and Ponnusamy \cite{AAP2019} (2019) & All of \(\SHz\) & \(\le 20.9197\)\\
Theorem~\ref{thm1} (this paper) & All of \(\SHz\) & \(\le 5/2\)\\
\bottomrule
\end{tabular*}
\end{table}

The harmonic Koebe bounds are known for several geometric subclasses.
Clunie and Sheil-Small \cite[Sections~5--7]{CSS1984} treated typically
real mappings and discussed starlike images and images convex in one
direction. Wang, Liang and Zhang \cite{WLZ2001} obtained the sharp
coefficient bounds for close-to-convex harmonic mappings.
One way to recover the analytic theory is to find \(|\epsilon|=1\)
for which \(h+\epsilon g\) is univalent. For \(n=2\), Bieberbach's
theorem and Schwarz's lemma then give
\[
 |a_2|\le |a_2+\epsilon b_2|+|b_2|\le 2+\tfrac12 .
\]
The shear theorem \cite[Theorem~5.3]{CSS1984} supplies such an
\(\epsilon\) when the image is convex in one direction.
Ponnusamy and Sairam Kaliraj \cite{PK2015} obtained coefficient
estimates of all orders under this univalence hypothesis. However,
Aydo\u{g}an, Bshouty, Lyzzaik and Sakar \cite{ABLS2019} showed
that the hypothesis can fail for every unimodular \(\epsilon\).
For estimates under a quasi-subordination hypothesis, see
Parashar and Anbareeswaran \cite{PA2026}.
Moreover, the proposed refinement \(2+\|\omega\|_\infty/2\) for maps with
\(\|\omega\|_\infty<1\) is a separate problem
\cite[Problem~3.2(b)]{BL2010}.

The passage from coefficients to geometry belongs to the theory
of linear invariant families developed by Pommerenke \cite{P1964}
for analytic functions (see also \cite{D1983}). In the harmonic setting,
Sheil-Small \cite{SS1990} related distortion, growth and covering
to the order \(\sup_{f\in\SH}|a_2(f)|\) of the family
(see also \cite[Section~6.4]{D2004}). An affine normalization
and Theorem~\ref{thm1} give \(\sup_{f\in\SH}|a_2(f)|=3\)
(Corollary~\ref{cor1}).
For the two orders, with and without the condition \(b_1=0\),
see \cite{Sc2000,SKSS2011,CHM2017}, and for their role in
coefficient estimates, see \cite{PKS2018}.
The change of base point above is expressed in terms of the
harmonic pre-Schwarzian derivative \cite{HM2015} and the associated
order function \cite{AHS2022}. For curvature in harmonic mapping
theory, see \cite{CDO2004}.

Our approach uses the Poisson integrals of step functions.
Their boundary values and dilatations have been studied in
\cite{HS1986,SS1989,W2002}. Bshouty, Lundberg and Weitsman
\cite{BLW2015} proved that every Jordan polygon admits such a
univalent parametrization. Later, Bshouty \cite{B2015} discussed
polygonal variations for the second coefficient problem, and
Weitsman \cite{W2024} proved an approximation theorem by univalent
Poisson integrals of step functions.

\subsection{Root pairing and the bound \texorpdfstring{\(5/2\)}{5/2}}

We outline the proof of Theorem~\ref{thm1}. The bound must be
independent of the number of arcs in a partition
of \(\T\). We consider step functions on these arcs and join
successive values by straight segments. Whenever the
resulting polygonal path returns to a vertex, the intervening
jumps sum to zero.

Suppose there are \(d\) independent return constraints. For a
maximizer of \(\re a_2\) chosen as in Section~\ref{sec3}, we select
one node from each of the \(d\) corresponding blocks. We write \(I\)
for the selection and \(\Prob(I)\) for its probability. The symbol
\(\E\) denotes the finite weighted average
\[
      \E[X]=\sum_I\Prob(I)X(I),\qquad \sum_I\Prob(I)=1.
\]
Section~\ref{sec4} specifies the weights, which need not be equal.
For \(\gamma=0\), Proposition~\ref{prop:stationarity} gives a polynomial
with roots \(\xi_1,\ldots,\xi_{d+5}\), counted with multiplicity, such that
\[
   2\ol{a_2}=\sum_{j=1}^{d+5}\xi_j-
       \E\!\left[\sum_{\eta\in I}\eta\right],
      \qquad \xi_j,\eta\in\T,\qquad |I|=d .
\]
The second term is the average of the sums of the selected nodes.
Estimating the two terms separately would give only \(2d+5\).

\begin{figure}[!htbp]
\centering
\begin{tikzpicture}[line width=.55pt, font=\small]
 \def\r{1.78}
 \draw[deep] (0,0) circle (\r);
 \foreach \a/\b in {34/146,214/326}{
  \draw[deep] (\a:\r)--(\b:\r);
  \foreach \t in {\a,\b} \filldraw[fill=white,draw=deep] (\t:\r) circle(2.3pt);}
 \foreach \t in {90,180,270} \fill[sea] (\t:\r) circle(2.8pt);
 \foreach \t in {60,120,240,300} {
   \begin{scope}[shift={(\t:\r)}]
   \fill[rust] (0,.135)--(.122,0)--(0,-.135)--(-.122,0)--cycle;
   \end{scope}}
 \node[deep] at (0,1.33) {\(3\)};
 \node[deep] at (0,0) {\(1\)};
 \node[deep] at (0,-1.33) {\(3\)};
 \begin{scope}[shift={(2.7,0)}]
 \filldraw[draw=deep,fill=white] (0,1.12) circle (2.3pt);
 \node[right] at (.23,1.12) {One endpoint is chosen on each chord.};
 \fill[sea] (0,.50) circle(2.8pt);
 \node[right] at (.23,.50) {One root is retained in each region.};
 \fill[rust] (0,-.0)--(.122,-.135)--(0,-.27)--(-.122,-.135)--cycle;
 \node[right] at (.23,-.135) {The other roots form two pairs.};
 \draw[deep!55] (-.15,-.58)--(7.15,-.58);
 \node[anchor=west,deep] at (-.15,-1.19)
 {\(\displaystyle 2|a_2|\ \le\ \underbrace{1}_{\text{retained part}}
                   +\underbrace{2+2}_{\text{two pairs}}=5.\)};
 \end{scope}
\end{tikzpicture}
\caption{A configuration with two chords and seven roots. The numbers
count roots on the circular arcs. Each contribution includes the
corresponding change in the mean of the selected endpoints.}
\label{fig:pairs}
\end{figure}
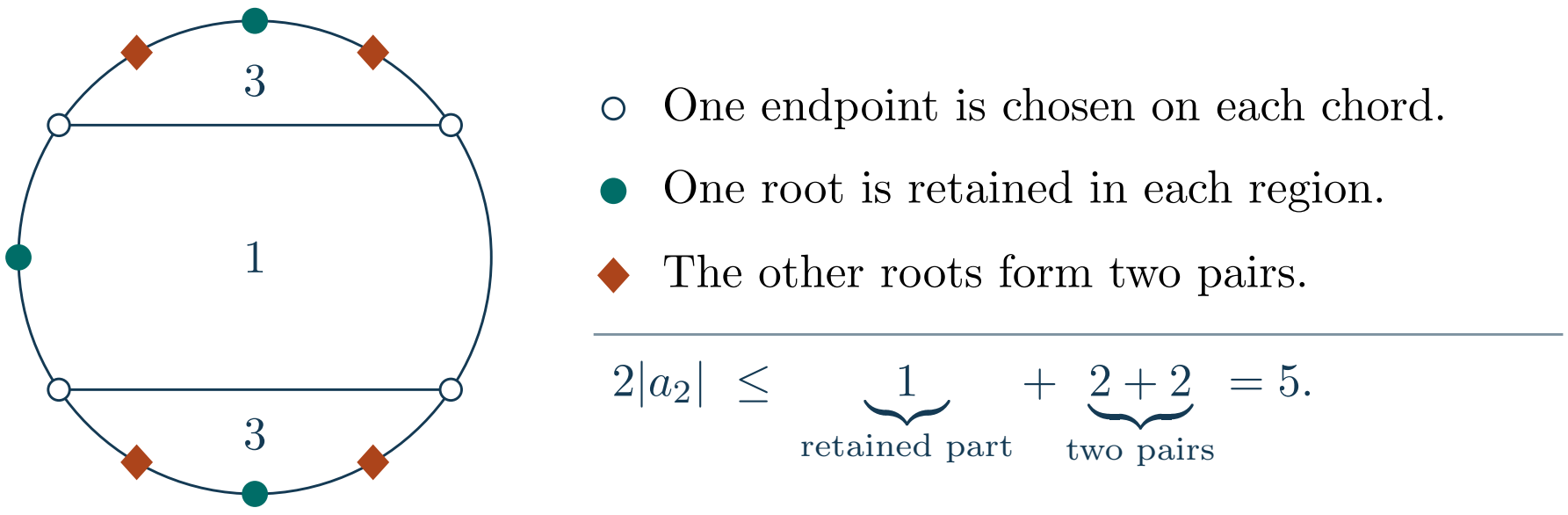

We split each constraint into two-point constraints and cancel
common roots. This gives a convex combination of simpler problems.
Write \(d\) again for the number of remaining constraints in one
of them. They correspond to \(d\) disjoint chords. Each chord contributes
one endpoint to \(I\). Each of the \(d+1\) regions contains an odd
number of roots on its circular boundary. Retaining one root per
region leaves exactly four roots, which can be grouped into two
pairs within regions. Figure~\ref{fig:pairs} shows an example.

Removing \(x,y\) multiplies the weight at \(\eta\) by
\(|\eta-x|\,|\eta-y|\). If the mean changes from \(\mu_o\) to \(\mu_n\),
the pair contributes \(x+y+\mu_n-\mu_o\). We prove that its modulus
is at most two. The retained roots, after subtraction of the final
mean, contribute at most one. Thus \(2|a_2|\le 1+2+2\).

The rest of this paper is organized as follows. In Sections~\ref{sec2} and~\ref{sec3}, we  justify the reduction to step
functions on finite partitions and describe the admissible variations.
Section~\ref{sec4} derives the root identity, and
Sections~\ref{sec5} and~\ref{sec6} prove the two estimates just
described. For equality, Section~\ref{sec7} recovers the factors
\(z-1,(z-1)^2,(z-1)^2\) from the three contributions. We give the
geometric applications in Section~\ref{sec8}.

\section{Step maps and lines through a vertex}\label{sec2}

We use the description of boundary step functions by a finite
partition of the circle into arcs, as in Sheil-Small \cite{SS1989}
and Bshouty, Lundberg and Weitsman \cite[Eq.~(1.1)]{BLW2015}.
Let \(\eta_1,\ldots,\eta_n\) be distinct points of \(\T\) in
counterclockwise order. We call them the nodes of the partition
and read indices modulo \(n\). The arcs need not have equal length.

Let the boundary function have constant value \(v_j\) on the open
arc from \(\eta_j\) to \(\eta_{j+1}\). We choose the additive constant
so that the function has mean zero and call its Poisson integral
a \emph{step map}. The jump at \(\eta_j\) is \(E_j=v_j-v_{j-1}\).
Joining the successive values \(v_j\) in order gives a closed
polygonal path, the \emph{boundary walk}. We use \(\Gamma\) for
the walk and its trace, counting all traversals when computing its
index.

\subsection{Rational representation and the index test}

For a polynomial \(A\) of degree at most \(s\), write
\(A^{\#_s}(z)=z^s\ol{A(1/\bar z)}\). The assigned degree \(s\)
is part of the notation. We omit it when it equals the degree of
\(A\). Write \(D(z)=\prod_j(z-\eta_j)\), so that \(D^\#=D/D(0)\).
There must be at least three nodes for the image to have interior.

\begin{lemma}\label{lem:grid}
Normalized step maps with \(h'(0)=1,\ g'(0)=0\) correspond to
polynomials \(P_h\) with \(P_h(0)=1,\ \deg P_h\le n-3\) through
\begin{equation}\label{gridform}
 h'=\frac{D(0)P_h}{D},\qquad
 g'=\frac{P_h^{\#_{n-2}}}{D},\qquad
 E_j=-2\pi iD(0)\frac{P_h(\eta_j)}{D'(\eta_j)} .
\end{equation}
The Jacobian is positive on \(\D\) if and only if \(P_h\) has no
zero there. With positive Jacobian, the map is univalent if and
only if the index of \(\Gamma\) at every point off the trace is
zero or one. For a fixed partition, the step maps in \(\SHz\)
form a compact set on which the arc values depend continuously
on the map.
\end{lemma}

\begin{proof}
Integration by parts in the Fourier coefficients gives
\begin{equation}\label{jumpformula}
 h'(z)=-\sum_j\frac{E_j}{2\pi i(z-\eta_j)},\qquad
 g'(z)=-\sum_j\frac{\ol{E_j}}{2\pi i(z-\eta_j)} .
\end{equation}
Both expressions are \(O(z^{-2})\) at infinity since the jumps
sum to zero. Each analytic part extends across the open arcs.
Differentiation of the constant boundary values gives
\(g'(\eta)=\eta^{-2}\ol{h'(\eta)}\) there. Reflection yields
\eqref{gridform}, with \(g'(0)=0\) removing the coefficient of
degree \(n-2\) in \(P_h\). Conversely,
\(\ol{D'(\eta_j)}=-\eta_j^{2-n}D'(\eta_j)/D(0)\), so the two
residues at each node are negative conjugates. They sum to zero
in each rational function. The jumps thus recover a step function,
uniquely after imposing mean zero.

Positive Jacobian requires \(h'\ne0\). Conversely, if
\(P_h=\prod_{l=1}^m(1-\alpha_l z)\) with \(|\alpha_l|\le1\),
then
\begin{equation}\label{blaschke}
 \omega(z)=\frac{z^{n-2-m}}{D(0)}
          \prod_{l=1}^m\frac{z-\ol{\alpha_l}}{1-\alpha_l z}.
\end{equation}
This is a nonconstant finite Blaschke product, as \(m\le n-3\).
Factors with \(|\alpha_l|=1\) reduce to constants.

For the index test, near \(\eta_j\) use the right half-plane coordinate
\[
   w=\frac{\eta_j-z}{\eta_j+z}=r e^{i(\pi/2-\pi s)},\qquad 0<s<1 .
\]
The singular primitive terms from \eqref{jumpformula} add to
\(-E_j\arg(w)/\pi\). Matching the values on the two half-axes gives
\begin{equation}\label{cap}
 f(z)=v_{j-1}+sE_j+S_j(w),
 \qquad S_j(0)=0,\qquad S_j\ \text{real analytic near }0.
\end{equation}
Thus the cluster set at the boundary is exactly \(\Gamma\).
For a fixed \(b\notin\Gamma\), all preimages form a compact
discrete set. Cut off small caps \(r<\epsilon\) at the nodes.
The remaining boundary traverses the semicircles with increasing
\(s\). By \eqref{cap} their images deform to the directed segments
by a straight-line homotopy avoiding \(b\). Since every preimage of \(b\) has multiplicity one,
the argument principle for sense-preserving harmonic
mappings \cite[Section~1.3, p.~9]{D2004} gives
\[
                    \# f^{-1}(b)=\operatorname{ind}(\Gamma,b).
\]
Two inverse neighborhoods over a point of the trace would also
overlap in image off the trace, which has empty interior. This
proves the test. For a univalent step map we also have
\begin{equation}\label{omission}
                        f(\D)\cap\Gamma=\varnothing ,
\end{equation}
by continuity of the inverse at every image point.

Finally, the possible zero-free polynomials above form a compact
coefficient set, by allowing \(n-3\) factors with \(|\alpha_l|\le1\)
and padding with zeros. Formula \eqref{gridform} gives convergence
of jumps and hence of the arc values. A limit still has positive
Jacobian by \eqref{blaschke}. Two preimages in the limit would
persist in disjoint small disks by local degree. This proves
compactness and the asserted continuity, since \(P_h\) is recovered
from \(h'\) and harmonic convergence implies convergence of the
derivatives on compact subsets.
\end{proof}

\subsection{Approximation with two prescribed coefficients}

\begin{lemma}\label{lem:approx}
Let \(f\in\SHz\) and \(0<r<1\). For every sufficiently large \(m\),
there is a step map \(F_m\in\SHz\) on the partition determined by
the roots of \(1+z^m\) such that
\[
          a_2(F_m)=r a_2(f),\qquad b_2(F_m)=r b_2(f).
\]
Moreover, step maps in \(\SHz\) approximate \(f\) together with
its first derivatives locally uniformly.
\end{lemma}

\begin{proof}
The map \(f_r(z)=f(rz)/r\) is an orientation-preserving embedding
on a neighborhood of the closed disk. On the closed disk it has a
positive lower Lipschitz bound. For nearby points this follows
from uniform continuity of the differential and a positive minimum
of its least singular value. For separated points it follows by
compactness. Truncate both analytic parts beyond degree two.
With a sufficiently high truncation the harmonic polynomial \(T\)
still has positive Jacobian and a lower Lipschitz bound \(c>0\),
by \(C^1\) approximation. Its second coefficients are the required ones.

Write \(H_0=T_z,\ G_0=\ol{T_{\bar z}}\) and take
\(m\ge4+\max(\deg H_0,\deg G_0)\). In \eqref{gridform} choose
\[
     D=1+z^m,\qquad P_h=H_0+G_0^{\#_{m-2}},\qquad
     P_h^{\#_{m-2}}=G_0+H_0^{\#_{m-2}}.
\]
The reflected terms vanish to order at least two at zero.
Also \(G_0(0)=0\), so \(\deg P_h\le m-3\).
On \(\T\), \(|G_0^{\#_{m-2}}|=|G_0|<|H_0|\).
Rouch\'e's theorem proves that \(P_h\) is zero-free on the closed disk.

To apply the index criterion in Lemma~\ref{lem:grid}, we show that
the boundary walk is a Jordan curve for large \(m\).
Let \(\gamma(t)=T(e^{it})\),
\(t_j=(2j-1)\pi/m\), \(\eta_j=e^{it_j}\). As \(\eta_j^m=-1\),
\[
 E_j=\frac{2\pi i}{m}
     \big(\eta_jH_0(\eta_j)-\ol{\eta_jG_0(\eta_j)}\big)
     =\frac{2\pi}{m}\gamma'(t_j).
\]
Traverse each jump at constant speed on the interval of length
\(2\pi/m\) centered at \(t_j\). The resulting parametrization
\(\beta\) satisfies \(\|\beta'-\gamma'\|_\infty=O(m^{-1})\),
using the essential supremum. Integrate along the shorter arc to get
\[
 |\beta(t)-\beta(u)|\ge
 \big(c-\tfrac{\pi}{2}\|\beta'-\gamma'\|_\infty\big)|e^{it}-e^{iu}|.
\]
For large \(m\) this is a Jordan curve. Its index is positive at
some point, since the map is open and the index counts preimages
off the walk. The index is therefore zero or one off the walk.
Lemma~\ref{lem:grid} gives univalence. For this fixed \(T\), both derivatives tend locally
uniformly to \(H_0,G_0\) as \(m\to\infty\). The means are zero.
As \(r\uparrow1\), we choose successively better truncations and,
for each truncation, a sufficiently fine partition.
\end{proof}

\subsection{Boundary arcs and zeros on the unit circle}

If \(E_j=0\), the two arcs adjacent to \(\eta_j\) have the same
boundary value. We may therefore merge them without changing the
Poisson integral. In the formula \(h'=P_h/(D/D(0))\) in
\eqref{gridform}, this removes the common factor \(1-z/\eta_j\)
from the numerator and denominator. We use the resulting partition
in this subsection so that every jump is nonzero and division by
\(E_j\) in the proof below is legitimate.

Each open arc of this partition represents one \emph{visit} to
its constant value, which we call a \emph{vertex}. An \emph{edge}
is one traversal of a segment of the boundary walk.

\begin{lemma}\label{lem:lines}
For a step map in \(\SHz\), edge interiors cannot cross transversely.
An overlapping segment can be traversed at most twice, in opposite
directions. A vertex belongs to the interior of at most one edge.
All zeros of \(P_h\) on \(\T\) are simple. Among all visits to one
vertex there is at most one such zero. There is none at a vertex
on the boundary of the convex hull or in the interior of an edge.
\end{lemma}

\begin{proof}
In the coordinates of \eqref{cap} write
\(x+iy=(f-v_{j-1})/E_j\). We have \(x=s+O(r)\) and
\(x_s=1+O(r)\), uniformly up to the ends. Over any compact
subinterval of \(0<x<1\) we may use \(x,r\) as parameters. Then
\[
          \left.\partial_r y\right|_x
          =\frac{x_s y_r-x_r y_s}{x_s}>0
\]
because the Jacobian of \((s,r)\mapsto w\) is \(\pi r>0\).
Since \(y(x,0)=0\), each interior point of the edge has a small
open left half-disk covered by the cap. Disjoint caps have disjoint
images. This rules out transverse crossings, repeated traversals in
the same direction and threefold overlaps. If a vertex lay inside
two edges, those caps would occupy both sides of a line. Points
approaching the vertex from a separate visit would enter an
occupied side by \eqref{omission}.

For the zeros, fix a vertex \(v\) and a line \(\Lambda\) through
\(v\). Consider disjoint arcs in the open disk ending at visits
to \(v\) and mapped into \(\Lambda\). Each maps to an interval on
one of the two rays of \(\Lambda\setminus\{v\}\), with \(v\) in its
closure. Two intervals on the same ray would intersect. Thus
\emph{there can be at most two such arcs in total}.

Suppose \(P_h\) has a zero of multiplicity \(m\ge1\) at a visit
to \(v\). It cannot be a node by \eqref{gridform}. Use the same
half-plane coordinate centered at the zero and write
\(F(w)=f(z(w))=H_1(w)+\ol{G_1(w)}\) near \(w=0\).
Both parts extend analytically and \(F(iy)=v\). Hence \(G_1'(iy)=\ol{H_1'(iy)}\). In particular
\[
 H_1'(w)=a w^m+O(w^{m+1}),\qquad
 G_1'(w)=b w^m+O(w^{m+1}),\qquad |a|=|b|>0.
\]
For a unit normal \(\lambda\) to \(\Lambda\), the harmonic function
\(u=\re(\bar\lambda(F-v))\) vanishes on the imaginary axis and
\[
          2u_w=\bar\lambda H_1'+\lambda G_1'.
\]
Let \(l\) be the vanishing order of \(u\) at zero. The image is
open, so \(l\) is finite. For every line we have \(l\ge m+1\).
Choosing \(\lambda^2=-a/b\) cancels the leading term in \(2u_w\)
and gives \(l\ge m+2\).

A harmonic function of order \(l\) has \(2l\) zero half-arcs
at that point. Indeed, a local analytic function with real part
\(u\) and value zero is the \(l\)-th power of a conformal coordinate.
The imaginary axis accounts for two half-arcs. The remaining ones
have distinct tangent rays, with exactly \(l-1\) in the right
half-plane. Thus every line through \(v\) receives at least \(m\)
interior arcs, and the special line receives at least \(m+1\).
Since \(m+1\le2\), we must have \(m=1\). The special line
already receives two arcs. A second zero over \(v\) would supply
at least one more arc on this very line.

Finally a supporting line of the convex hull receives no arc,
since the open image lies inside the hull by Poisson averaging.
The line of an edge through an interior point \(v\) of that edge
receives no arc approaching \(v\), by \eqref{omission}. This proves
both exclusions.
\end{proof}

\section{Parallel variations and the return intervals}\label{sec3}

Fix a partition of \(\T\) into arcs for which there is at least one
step map in \(\SHz\). Among these maps we first maximize a given
real linear functional of the arc values. For instance, we may take
the real part of a coefficient or of a derivative evaluation.
Among all maximizers of this functional we then choose one for
which \(\sum_j|v_j|^2\) is largest. Both maxima exist by
Lemma~\ref{lem:grid}. The strict convexity of this sum rules out
a nonconstant line segment of maximizers with the chosen map in
its interior.

In Sections~\ref{sec3} and~\ref{sec4}, a maximizer on a fixed
partition is always chosen in this way. We keep every zero jump
equal to zero during the variations. We call the nodes with nonzero
jumps \emph{active} and use only these nodes in \(D\) and \(P_h\),
as in Section~\ref{sec2}. The sum \(\sum_j|v_j|^2\) still counts
all arcs of the original partition.

\subsection{Counting constraints by moving in one direction}

\begin{lemma}\label{lem:parallel}
Let the chosen maximizer have \(n\) nonzero jumps, \(V_0\) distinct
vertices and \(l\) circular zeros of \(P_h\). Then
\begin{equation}\label{count}
             d:=n-V_0=n-3-l .
\end{equation}
The convex hull has three extreme points, and no vertex is in the
interior of an edge. Each nonextreme vertex has exactly one circular
zero among its visits. Small changes in the values on the arcs between
successive active nodes preserve univalence provided that the
perturbed map remains normalized and sense-preserving and that
repeated visits to each vertex still have the same value.
\end{lemma}

\begin{proof}
We first show that a small displacement of the vertices preserves
the index of the boundary walk at correspondingly displaced test
points. For now we require each vertex in the interior of an edge
to remain on that edge, allowing its position along the edge to vary. Subdivide
the edges at all such vertices. By Lemma~\ref{lem:lines}, overlaps
become whole subsegments with opposite traversals. Drawing each
segment just once gives a finite plane graph. The order of the
subdivision points persists under the specified small changes.

Linear interpolation of the vertex displacements on each segment
gives a field \(u\) on the graph with Lipschitz constant \(L=o(1)\).
Indeed, the slopes tend to zero. For two incident segments their
distinct outgoing rays bound the sum of the distances to the
common endpoint by a fixed multiple of the distance between the
two points. Disjoint segments are a positive distance apart.
Extend each coordinate \(u_j\) to the plane by
\(\inf_p(u_j(p)+L|z-p|)\), where \(p\) ranges over the graph.
The extension agrees on the graph and has vector Lipschitz
constant at most \(\sqrt2 L<1\). Thus \(z\mapsto z+t u(z)\) is
a homeomorphism for \(0\le t\le1\), by solving for its inverse
by contraction. It carries the original walk to the new one at
\(t=1\), up to reparametrization. Moving a test point by these
same homeomorphisms preserves the index. Lemma~\ref{lem:grid}
therefore gives univalence for the perturbed map whenever its
Jacobian stays positive.

We next count the variations that preserve the normalization and
the circular zeros. For a fixed direction \(e\in\T\), we replace \(E_j\)
by \(E_j+t e s_j\), with \(t,s_j\in\R\), and recenter the arc values
to have mean zero. Closure and the two derivative normalizations
require only
\[
                 \sum_j s_j=0,\qquad \sum_j s_j/\eta_j=0 .
\]
These are at most three real equations. By \eqref{jumpformula},
keeping a given circular zero \(\rho\) requires
\[
                    \sum_j s_j\frac{\rho}{\rho-\eta_j}=0.
\]
This costs just one more real equation, because
\(\re(\rho/(\rho-\eta_j))=1/2\). There are therefore at least
\(n-3-l\) real degrees of freedom. The circular zeros are simple.
After their fixed factors are removed from \(P_h\), the remaining
factor is zero-free on the closed disk and stays so for both signs
of small \(t\). Thus positive Jacobian is preserved.

It remains to count the conditions that keep repeated visits
together and preserve the incidences of vertices and edges.
Let \(r_v\) be the number of visits to \(v\). Let \(q\) count
vertices interior to an edge and \(s\) count extreme points of
the hull. Imposing equality of repeated visits costs at most
\(\sum_v(r_v-1)=n-V_0\) real equations, since all displacements
are parallel to \(e\). Fixing the division ratio of each of the
\(q\) vertices costs at most one real equation per vertex.
If a nonzero motion remained, the index argument would give univalence
for small \(t\) of both signs. The first objective must then
be constant, whereas the second is strictly convex in \(t\)
because some jump changes. This is impossible at the chosen maximum.

By Lemma~\ref{lem:lines}, \(l\le V_0-s-q\), since extreme points
and vertices in edge interiors are disjoint classes. The hull has
interior, so
\[
       n-V_0+q\ \ge\ n-3-l\ \ge\ n-V_0+q+(s-3)
                                      \ \ge\ n-V_0+q .
\]
All inequalities are equalities. If \(q>0\), take \(e\) parallel
to an edge containing such a vertex and omit that one division
equation. A nonzero motion now exists. The two endpoints and the
vertex move along the edge line, so the vertex stays between the
endpoints for small \(t\) of either sign. All other constraints
still hold, giving the same contradiction. Hence \(q=0\), and the
equalities prove every assertion.
\end{proof}

\subsection{From returns to disjoint blocks}

Mark one point of each visit on the circle. Each jump is located
between two consecutive marks. A block of nodes will be called
closed if its jumps sum to zero. Blocks are \emph{noncrossing}
if no two have nodes alternating in cyclic order.

\begin{lemma}\label{lem:blocks}
The active nodes of the chosen maximizer admit a noncrossing partition
into an outer block \(B_0\) of size at least three and \(d\)
inner blocks of size at least two. The original jumps close on
each block. For new jumps with total sum zero, closure on the
inner blocks is equivalent to preservation of all equalities
of repeated visits.
\end{lemma}

\begin{proof}
Join two marks over the same vertex \(v\) by a chord. Its image
is a Jordan curve with the endpoints identified, by univalence
and \eqref{omission}. The two parts of the disk have images on
different sides of this curve. Indeed, near an interior point
of the chord the local diffeomorphism takes its two sides to
the two local sides of the Jordan curve, and each part has
connected image. Any other vertex lies off the curve. By approaching
its marks from inside the disk, we see that all those marks are on
one side of the chord. Furthermore all extreme vertices other than
\(v\) are on the unbounded side in the image. A ray directed out of
the convex hull connects each such vertex to infinity.

Consequently, among the cyclic gaps between successive marks over
\(v\), one gap contains all marks over extreme vertices other than
\(v\). For a single visit take the entire complementary arc as
this gap. Keep the other \(r_v-1\) gaps and call their sets of
jumps \emph{return intervals}. Indeed, a gap containing one mark
over another extreme vertex must contain them all by the preceding
chord argument. No retained gap contains an extreme mark in its
interior.

Cut the order at an extreme mark. The \(d\) return intervals
are now ordinary intervals of jumps. Any two are disjoint or
nested, since alternating endpoints over two different vertices
were excluded above. For each interval remove its maximal proper
return subintervals and use the remaining jumps as one inner block.
The first and last jumps survive, since no proper return interval
can share either end. These jumps are distinct because consecutive
visits differ. Put all jumps outside the maximal intervals in
\(B_0\). This partition is noncrossing. Erasing the maximal
returns from the original walk leaves a closed walk still visiting
all three extreme vertices, so \(B_0\) has at least three jumps.

Closure on the \(r_v-1\) returns at \(v\) says exactly that its
\(r_v\) visits agree, by following them in order from the omitted
gap. The sum on a return interval equals the sum on its block plus
the sums on its maximal proper subintervals. Induction from the
shortest intervals proves the equivalence with block closure.
Total closure accounts for \(B_0\).
\end{proof}

\begin{figure}[!htbp]
\centering
\begin{tikzpicture}[x=1.28cm,y=1cm, line width=.55pt, font=\small]
 \draw[deep] (0,0)--(8,0);
 \foreach \x/\v in {0/A,1/X,2/Y,3/Z,4/Y,5/X,6/B,7/C,8/A}{
    \fill[deep] (\x,0) circle(1.7pt);
    \node[below=3pt] at (\x,0) {\(\v\)};}
 \foreach \x/\j/\c in {.5/1/deep,1.5/2/sea,2.5/3/rust,3.5/4/rust,4.5/5/sea,5.5/6/deep,6.5/7/deep,7.5/8/deep}
    \node[draw=\c,fill=white,text=\c,circle,minimum size=13pt,inner sep=1.1pt] at (\x,0){\(\j\)};
 \draw[sea,rounded corners=2pt] (1,.13) -- (1,1.21) -- (5,1.21) -- (5,.13);
 \draw[rust,rounded corners=2pt] (2,.13) -- (2,.65) -- (4,.65) -- (4,.13);
 \node[above,sea] at (3,1.21) {\(X\) to \(X\)};
 \node[above,rust] at (3,.65) {\(Y\) to \(Y\)};
 \node[anchor=west,deep] at (5.35,1.28) {\(B_0=\{1,6,7,8\}\)};
 \node[anchor=west,sea] at (5.35,.87) {\(B_1=\{2,5\}\)};
 \node[anchor=west,rust] at (5.35,.46) {\(B_2=\{3,4\}\)};
\end{tikzpicture}
\caption{The marks are labelled by their vertices, with the first mark
repeated at the cut. The circled numbers label jumps. Removing the
inner return \(E_3+E_4=0\) from the longer return
\(E_2+E_3+E_4+E_5=0\) leaves \(E_2+E_5=0\).}
\label{fig:returns}
\end{figure}
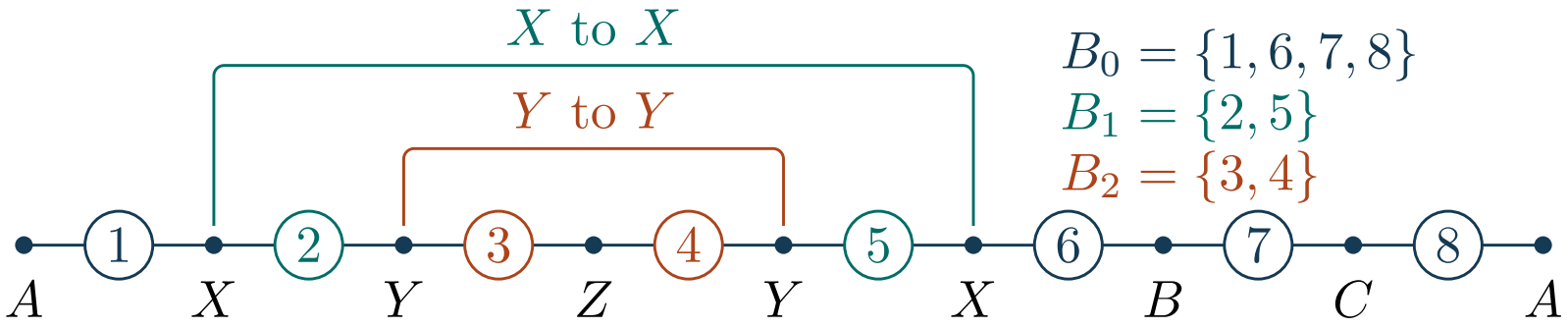

\subsection{The common argument of the determinant terms}

Let \(C\) be the monic polynomial whose roots are the \(l=n-d-3\)
circular zeros in Lemma~\ref{lem:parallel}. For each inner block put
\begin{equation}\label{rows}
  L_B(v)=\sum_{\eta\in B}\ell_\eta v(\eta),\qquad
  \ell_\eta=\kappa\frac{\eta C(\eta)}{D'(\eta)}, \qquad |\kappa|=1.
\end{equation}
We order the inner blocks once and for all. A \emph{selection}
\(I=(t_1,\ldots,t_d)\) chooses one node from each, listed in
block order. Set \(\Delta(I)=\prod_{j<k}(t_k-t_j)\).

\begin{lemma}\label{lem:sign}
There are \(\kappa\in\T\) and \(\chi\in\R\) such that for every
inner node \(\eta\) and every selection \(I\),
\begin{equation}\label{sign}
 \ol{\ell_\eta}=\eta^{d-1}\ell_\eta,\qquad
     w_I:=\Delta(I)\prod_{t\in I}\ell_t\ \in e^{i\chi}(0,\infty).
\end{equation}
\end{lemma}

\begin{proof}
Write the node angles \(\theta_j\) and the root angles \(\psi_\rho\)
in the order cut at an extreme mark. The half-angle formula gives
\[
 \frac{\eta_j C(\eta_j)}{D'(\eta_j)}
  =c\,e^{-i(d-1)\theta_j/2}
    \frac{\prod_\rho\sin((\theta_j-\psi_\rho)/2)}
         {\prod_{i\ne j}\sin((\theta_j-\theta_i)/2)}
\]
with a constant \(c\ne0\) independent of \(j\). Choose \(\kappa\)
so that \(\kappa c>0\). This gives the first identity, and the
phases cancel against the phases of the Vandermonde factors.

Take consecutive nodes of one inner block in this linear order.
All visits between them are to nonextreme vertices. If such a
vertex occurs between them, all its visits lie there. Indeed its
visits lie in the defining return interval by chord separation.
Within that interval the gaps between its successive marks are
proper returns, so none can straddle a surviving node of the block.
Conversely every proper return between the two nodes comes from
one of these vertices.

From one node to the next the real factor in the last display
changes sign precisely when the intervening visit has no circular
zero. Between the chosen two nodes the number of these visits is
therefore \(\sum_v(r_v-1)\), summed over the intervening vertices,
by Lemma~\ref{lem:parallel}. This is exactly the number of inner
blocks lying between the nodes. Switching a selection from the
first node to the second crosses one selected point of each of
those blocks, producing the same sign in the Vandermonde product.
The signs cancel. All selections are connected by such switches.
\end{proof}

\section{Interpolation and stationarity}\label{sec4}

We first isolate the finite algebra. Let \(L\) have \(d\) rows
as in \eqref{rows}, with disjoint nonempty supports on \(\T\) and
coefficients satisfying \eqref{sign}. We allow arbitrary such
coefficients in the next two subsections. The union of the supports is
\(\mathcal N\), of size \(N\), and \(D_1=\prod_{t\in\mathcal N}(z-t)\).
By \eqref{sign}, the numbers \(w_I\) are nonzero and have the
same argument. Thus the probabilities and the averages used in
the introduction are given by
\[
 \Prob(I)=\frac{w_I}{\sum_J w_J}
   =\frac{|\Delta(I)|\prod_{t\in I}|\ell_t|}
          {\sum_J|\Delta(J)|\prod_{t\in J}|\ell_t|},
 \qquad
 \E[X]=\sum_I\Prob(I)X(I).
\]
The sums range over all selections of one node from each row.
For a polynomial depending on \(I\), we average its coefficients
with these same weights. In particular, we set
\begin{equation}\label{law}
 \begin{gathered}
 V_I(z)=\prod_{t\in I}(z-t),\qquad M=\sum_{t\in I} t,\qquad Z=V_I(0),\\
 R=\E V_I,\qquad \mu=\E M=\sone(R),\qquad p=\E Z=R(0).
 \end{gathered}
\end{equation}
Here \(\sone\) means the sum of roots with multiplicity, with
\(\sone(1)=0\). A complex random variable has variance
\(\Var Y=\E|Y-\E Y|^2\).
For example, with one row supported on \(a,b\), choose \(a\) with
probability \(\lambda=|\ell_a|/(|\ell_a|+|\ell_b|)\). Then
\(R(z)=\lambda(z-a)+(1-\lambda)(z-b)\) and \(Z=-M\).
For several rows the Vandermonde factor couples the choices, yet
the two variances still agree, as we show next.

For \(d=0\) the unique selection is empty, \(V_I=R=1\) and
\(M=\mu=0\). We use this convention throughout.

\subsection{One column and two columns}

\begin{lemma}\label{lem:columns}
The polynomial \(R\) is the unique monic solution of degree \(d\)
to \(L(R)=0\). For \(d>0\) let \(\I v\) have degree less than \(d\)
and satisfy \(L(\I v)=L(v)\), and let \(\I_Iv\) interpolate the
data \(v\) on \(I\) in the same degrees. Then
\begin{equation}\label{onecolumn}
                        \I v=\E\I_I v .
\end{equation}
The coefficients of \(z^{d-1}\) and \(z^0\) in \(\I_I v\)
have equal variances. In particular,
\begin{equation}\label{varM}
                     \Var M=\Var Z=1-|p|^2 .
\end{equation}
\end{lemma}

\begin{proof}
The determinant of the moment matrix
\(\mathcal B=[L(1),L(t),\ldots,L(t^{d-1})]\) is \(\sum_I w_I\)
by expanding the rows. In particular, it is nonzero. Replacing one
column by \(L(v)\) and expanding in the same way gives
\eqref{onecolumn} by Cramer's rule \cite{HJ2013}. With \(v=t^d\),
\(\I_Iv=z^d-V_I\). This proves the assertion about \(R\).

For linear functionals \(\lambda,\nu\) on polynomials, put
\[
 [P,Q]_{\lambda,\nu}=
   \lambda(P)\nu(Q)-\lambda(Q)\nu(P).
\]
Replacing two columns instead gives
\begin{equation}\label{twocolumn}
 \E[\I_I u,\I_I v]_{\lambda,\nu}
       =[\I u,\I v]_{\lambda,\nu}.
\end{equation}
Indeed, take \(\lambda,\nu\) first to extract two distinct
coefficients. Replace the corresponding columns by \(L(u),L(v)\).
Dividing the determinant by \(\det\mathcal B\) amounts to
multiplying the new matrix on the left by \(\mathcal B^{-1}\).
All unchanged columns become coordinate vectors, leaving the
two-by-two determinant on the right. Expanding by rows first
gives the left side. Bilinearity proves the general case. For
\(d=1\) both determinants vanish.

Apply \eqref{twocolumn} to the two data sets \(v\) and
\(v^*(t)=t^{d-1}\ol{v(t)}\), extracting the coefficients of
degrees \(d-1\) and \(0\). The interpolant of
\(v^*\) is the reflection in degree \(d-1\) of the interpolant
of \(v\) on the same selection. If \(a_I,c_I\) denote the highest
assigned and constant coefficients of \(\I_Iv\), the determinant
identity becomes
\[
          \E(|a_I|^2-|c_I|^2)=|\E a_I|^2-|\E c_I|^2 .
\]
For \(v=t^d\) these coefficients are \(M,-Z\), and \(|Z|=1\).
This proves \eqref{varM}, including the trivial empty case.
\end{proof}

\subsection{Two consequences for the unit circle}

Define
\begin{equation}\label{UW}
 R_c=\E(D_1/V_I),\qquad
 U(z)=\E\frac1{V_I(z)}=\frac{R_c(z)}{D_1(z)},\qquad
 W(z)=\E\frac{Z}{V_I(z)}=\frac{D_1(0)R_c^\#(z)}{D_1(z)} .
\end{equation}
Indeed \(V_I^\#=\ol Z V_I\), and the same reflection formula holds
for \(D_1/V_I\), whose value at zero is \(D_1(0)\ol Z\).
The subscript \(c\) indicates the complementary selection.

\begin{lemma}\label{lem:kernel}
For \(Y=V_I\) and for \(Y=D_1/V_I\), write \(A=\E Y\). Then
\begin{equation}\label{diagonal}
 (1-|z|^2)\E|Y(z)|^2=|A^\#(z)|^2-|zA(z)|^2.
\end{equation}
The zeros of \(A\) lie in the closed disk. A circular zero must
be a zero of every \(Y\). In particular, if each block has at
least two nodes, both \(R\) and \(R_c\) have all their zeros in
the open disk. For \(Y=V_I\) we also have
\begin{equation}\label{crosskernel}
 (z-y)\E[V_I(z)V_I^\#(y)]
       =zR(z)R^\#(y)-yR(y)R^\#(z).
\end{equation}
\end{lemma}

\begin{proof}
For \eqref{crosskernel}, evaluate \eqref{twocolumn} at \(z,y\)
with data \(t^d,t^{-1}\). The two interpolants are
\[
             z^d-V_I(z),\qquad \frac{1-V_I^\#(z)}{z}.
\]
After multiplication by \(zy\), the constant and linear terms
agree by \eqref{onecolumn}. The remaining identity is
\[
 \E\big[zV_I(z)V_I^\#(y)-yV_I(y)V_I^\#(z)\big]
             =zR(z)R^\#(y)-yR(y)R^\#(z).
\]
Since \(V_I^\#=\ol Z V_I\), the products on the left are equal
before multiplication by \(z\) and \(y\). This gives \eqref{crosskernel}.
Taking \(y=1/\bar z\) and then using continuity proves
\eqref{diagonal} for \(V_I\).

For the complement, take \(v_z(t)=1/(z-t)\) away from the nodes.
Direct interpolation gives
\begin{equation}\label{resolvent}
 (\I_Iv_z)(y)=\frac{V_I(z)-V_I(y)}{(z-y)V_I(z)} .
\end{equation}
Its highest assigned and constant coefficients are
\(1/V_I(z)\) and \((1-Z/V_I(z))/z\). Equating their variances yields
\[
       (1-|z|^2)\E|1/V_I(z)|^2=|W(z)|^2-|zU(z)|^2 .
\]
Multiply by \(|D_1(z)|^2\) and use \eqref{UW}. The polynomial
identities extend across all exceptional points. They are immediate
for \(d=0\).

For \(|z|>1\) the left side of \eqref{diagonal} is negative.
If \(A(w)=0\) on \(\T\), then \(A^\#(w)=0\) too. At \(z=rw\)
the right side is \(O((1-r)^2)\), so \(\E|Y(w)|^2=0\).
When all blocks have size at least two every node can be selected
and can be omitted. This proves the strict zero location.
\end{proof}

For later use put \(B_A=A^\#/A\). Division of \eqref{diagonal} by
\(|A|^2\) gives the dimension-independent estimate
\begin{equation}\label{relative}
 \E\left|\frac{Y(z)}{A(z)}-1\right|^2
  =\frac{1-|B_A(z)|^2}{|z|^2-1}
  \le\frac1{|z|^2-1},\qquad |z|>1 .
\end{equation}

\subsection{Moving one circular zero}

We now apply the preceding identities to a maximizer chosen as
in Section~\ref{sec3}. Its rows are given by \eqref{rows}.
We write \(D=D_0D_1\), where \(D_0\) corresponds to the outer block.
It is convenient to work in the exterior disk, where the analytic
derivative is represented by
\[
    \HH(z)=\ol{h'(1/\bar z)},\qquad
    H=2\ol{a_2},\qquad b=2b_2,\qquad K_0=C(0)/D(0).
\]
In particular \(\HH(z)=1+H/z+O(z^{-2})\).

\begin{lemma}\label{lem:variation}
With the law \eqref{law} of the inner blocks,
\begin{align}
    g'(z)&=\frac{zC(z)R(z)}{D(z)},&
    \HH(z)&=\frac{z^3 C(z)R(z)}{D(z)},                                    \label{exterior}\\
    H&=\sone(D)-\sone(C)-\mu,& b&=K_0p .                                  \label{Hp}
\end{align}
A root \(\rho\) of \(C\) can move independently a small distance
on \(\T\), with \(R\) recomputed from the block equations.
If \(\rho\) is replaced by \(x\), the resulting product satisfies
\begin{equation}\label{variation}
 \left.\partial_x(C_xR_x)(z)\right|_{x=\rho}
    =-\frac{C(z)}{z-\rho}R(\rho)\E\frac{V_I(z)}{V_I(\rho)} .
\end{equation}
\end{lemma}

\begin{proof}
The monic numerator \(P_h^{\#_{n-2}}\) of \(g'\) has the form
\(zC\widehat R\), with \(\widehat R\) monic of degree \(d\)
by \eqref{count}. Its residues on a block are
\(\kappa^{-1}\ell_\eta\widehat R(\eta)\). They sum to zero by
\eqref{jumpformula} and block closure. Thus \(L(\widehat R)=0\),
so Lemma~\ref{lem:columns} gives \(\widehat R=R\).
Reflection gives \(\HH=z^2 g'\) as rational functions.
The expansions at infinity and zero give \eqref{Hp}.

Replacing \(\rho\) by \(x\) multiplies the column at \(t\) by
\((t-x)/(t-\rho)\). Keep \(\kappa\) fixed. The moment matrix
remains invertible near \(\rho\), hence the monic solution \(R_x\)
depends holomorphically on \(x\), and its zeros stay in \(\D\).
For \(x\) on the circle, reflection of \(z C_x R_x\) in degree
\(n-2\) gives a normalized \(P_{h,x}\) with no zeros in \(\D\).
The residue sums ensure block closure. Lemmas~\ref{lem:blocks}
and~\ref{lem:parallel} give univalence for all these small changes.

Let a dot denote \(\partial_x\) at \(x=\rho\). Differentiation gives
\(L(\dot R)=L(R(t)/(t-\rho))\). The polynomial
\[
             \frac{R(z)-R(\rho)V_I(z)/V_I(\rho)}{z-\rho}
\]
has degree less than \(d\) and interpolates the data on \(I\).
Its mean is therefore \(\dot R\). Using
\(\dot C=-C/(z-\rho)\) proves \eqref{variation}. For \(d=0\) the
displayed numerator is zero and the same formula holds.
\end{proof}

\subsection{Polynomial reduction at a maximizer}

We need the same calculation twice, first for the coefficient bound
and then for the equality case. A tangential variation at a root of
\(C\) will give a real value there. Subtracting a reflected function
then produces a zero, which cancels that factor of \(C\).
For a rational function \(F\) set \(F^*(z)=\ol{F(1/\bar z)}\).
Suppose \(F\) is real at the roots of \(C\) and has at most
simple poles on the circle, all at inner nodes, with residues
of the form
\begin{equation}\label{residueform}
      r_\eta=\eta R(\eta) A_B\ell_\eta \quad(\eta\in B)
\end{equation}
for a scalar \(A_B\) depending only on the block. Define
\begin{equation}\label{stationaryP}
            \RP_F=\frac{D}{C}\,z(F-F^*).
\end{equation}
All circular singularities of \(\RP_F\) are removable. Indeed,
\(C\) has simple zeros off the nodes and \(F-F^*\) vanishes there.
Moreover
\begin{equation}\label{rowP}
                         L(\RP_F/t^3)=0 .
\end{equation}
To see this, \(F^*\) has residue \(-\eta^2\ol{r_\eta}\) at \(\eta\).
By \eqref{rows} and \eqref{sign},
\[
 \RP_F(\eta)=\frac{\eta D'(\eta)}{C(\eta)}
              (r_\eta+\eta^2\ol{r_\eta})
       =\kappa\eta^2\big(A_B\eta R(\eta)+\ol{A_B}R^\#(\eta)\big).
\]
Multiplication by \(\ell_\eta/\eta^3\) and summation over \(B\)
gives \(\kappa(A_B L_B(R)+\ol{A_B L_B(R)})=0\).

Here is a useful way to recognize \eqref{residueform}. For \(d>0\)
every coefficient or evaluation of \(\I v_z\) is a fixed linear
combination of the \(L_B(v_z)\) as a function of \(z\).
Averaging \eqref{resolvent} shows, in particular, that for constants
\(a_B,c_B\),
\begin{equation}\label{linearres}
 U(z)=\sum_B a_B L_B(v_z),\qquad 1-W(z)=z\sum_B c_B L_B(v_z).
\end{equation}
There are no residues to check if \(d=0\).

\begin{proposition}\label{prop:stationarity}
Let \(|\gamma|<1\). For a maximizer of \(\re(H+\gamma b)\)
chosen as in Section~\ref{sec3}, there is a monic polynomial \(P\) of degree
\(d+5\), with all roots on \(\T\) and divisible by \(D_0\), such that
\begin{equation}\label{reduction}
 \begin{gathered}
    L(P/t^3)=0,\qquad
    \sone(P)-\mu=H+\gamma b-\ol{\gamma b},\qquad
    b=-p/P(0).
 \end{gathered}
\end{equation}
\end{proposition}

\begin{proof}
Comparing the next-to-leading and constant coefficients in
\eqref{variation} gives
\[
 \dot H=-R(\rho)U(\rho),\qquad
 \dot b=K_0 R(\rho) W(\rho)/\rho .
\]
Consequently the derivative of the objective along \(x=\rho e^{is}\)
at \(s=0\) is \(\im F(\rho)\), where
\[
                   F(z)=R(z)\{zU(z)-\gamma K_0 W(z)\}.
\]
It vanishes by stationarity. If \(C=1\) this condition is empty.
By \eqref{linearres} the residues have form \eqref{residueform}
with \(A_B=a_B+\gamma K_0 c_B\). We may take \(P=\RP_F\)
in \eqref{rowP}.

To see the roots, put
\[
 Q=zD_1F=zR\{zR_c-\gamma K_0D_1(0)R_c^\#\}.
\]
This is monic of degree \(N+2\) and \(Q(0)=0\).
Both \(R,R_c\) have their zeros in \(\D\) by Lemma~\ref{lem:kernel}.
Since \(|R_c|=|R_c^\#|>0\) on \(\T\) and \(|\gamma|<1\),
Rouch\'e's theorem puts all zeros of \(Q\) in \(\D\).
Reflection gives
\[
               P=\frac{D_0}{C}\{Q-D_1(0)Q^\#\}.
\]
The expression in braces is monic of degree \(N+2\). All its
zeros are on \(\T\) because \(Q/Q^\#\) is a finite Blaschke
product. The already verified cancellation on \(\T\) removes
all factors of \(C\) and none of \(D_0\). The degree is
\[
                (n-N)+(N+2)-(n-d-3)=d+5 .
\]
Also \(P(0)=-1/K_0\). At infinity,
\(RU=1+O(z^{-2})\) by \eqref{law}, and \(RW=p+O(z^{-1})\).
Thus \(F=z-\gamma b+O(z^{-1})\), while \(F(0)=-\gamma b\).
Using \(D/C=z^{d+3}(1-(H+\mu)/z+O(z^{-2}))\) in
\eqref{stationaryP} proves \eqref{reduction}.
\end{proof}

For example, if \(d=0\) and \(\gamma=0\), then \(F(z)=z\)
and \(P=D(z)(z^2-1)/C(z)\). After cancellation exactly five
circular roots remain. The next two sections deal with the
additional roots present when vertices are repeated.

\section{Pairing the circular roots}\label{sec5}

We work with disjoint noncrossing row supports satisfying
\eqref{sign}. Let \(P\) be any monic polynomial of degree \(d+5\)
with all its roots on \(\T\) and with \(L(P/t^3)=0\).
For this section the roots may coincide with one another or with
nodes. The extra five degrees will be accounted for by one retained
term and two pairs of roots. We shall estimate the two quantities
\begin{equation}\label{pairdata}
    \sone(P)-\sone(R),\qquad -R(0)/P(0).
\end{equation}
The objective in Proposition~\ref{prop:stationarity} motivated
the choice of these quantities.

\subsection{Reducing to chords}

\begin{lemma}\label{lem:split}
The pair \eqref{pairdata} is a convex combination of the same
pairs for systems in which every row consists of two nodes and
\(P\) is nonzero at those nodes. A system with no rows is allowed.
The rational function \(R/P\) is the corresponding convex
combination of the reduced quotients, with exactly the same weights.
\end{lemma}

\begin{proof}
The terms \(v_t=\ell_t t^{-3}P(t)\) all lie on one real line
through zero. Indeed, \(\ol{v_t}=\ol{P(0)}v_t\), by \eqref{sign}
and \(P^\#=\ol{P(0)}P\).
In each row they sum to zero. Put each zero term in a row of
its own. On the line, match positive terms against negative terms
until all mass is used, splitting the larger magnitude at each
step if necessary. This writes the original row as a sum of rows
on one or two nodes. Every new coefficient is a positive multiple
of the corresponding old one, and each new row still annihilates
\(P/t^3\).

Take one such row from each original row to form \(L_\nu\).
The determinants \(Z_\nu=\det[L_\nu(1),\ldots,L_\nu(t^{d-1})]\)
are nonzero and have the same argument, since each selection
term is a positive multiple of an original term. If \(R_\nu\)
is the new monic solution, then
\begin{equation}\label{mixture}
 R=\sum_\nu\lambda_\nu R_\nu,\qquad
 \lambda_\nu=\frac{Z_\nu}{\sum_\beta Z_\beta}>0,\qquad
 \sum_\nu\lambda_\nu=1 .
\end{equation}
Indeed, both the numerator and the denominator in
\(R=(\sum_I w_I V_I)/(\sum_I w_I)\) are multilinear in the
rows. Comparing the next-to-leading and constant coefficients
gives the claim for \eqref{pairdata} before cancellation.

If a row in a subsystem is supported on the single node \(a\),
then \(P(a)=R_\nu(a)=0\). We can therefore divide both polynomials
by \(z-a\) and omit that row, provided we multiply each remaining
column at \(t\) by \(t-a\). Substitution preserves
both row equations. The factors in \(\Delta(I)\) involving \(a\)
are \(\pm\prod_{t\in I\setminus\{a\}}(t-a)\), with sign fixed
by the deleted row's position. Thus the common argument is
preserved. To restore the reflection rule multiply all remaining
columns by a unit scalar \(\lambda\) with
\(\lambda/\bar\lambda=-1/a\), using
\(\ol{t-a}=-(t-a)/(ta)\). The monic solution is the divided
polynomial by uniqueness. These cancellations preserve
\eqref{pairdata} and \(R_\nu/P\) exactly. The surviving pairs
inherit noncrossing from the original supports.
\end{proof}

\subsection{Parity of the root count in each region}

Reindex a reduced system with \(d\) rows. Join the two nodes of
each row by a straight chord. They divide \(\D\) into \(d+1\)
regions. A root is counted in the unique region incident with it
on the circle. All counts include multiplicities.

\begin{lemma}\label{lem:odd}
Each region has an odd number of roots of \(P\).
\end{lemma}

\begin{proof}
Cut the circle away from all roots and nodes, and write
\(t=e^{i\theta_t}\) in the resulting order. By \eqref{sign},
\(\ell_t=\epsilon_t|\ell_t|e^{-i(d-1)\theta_t/2}\) with
\(\epsilon_t\in\{1,-1\}\). For a chord with \(a\) before \(b\),
let \(k\) be the number of chords whose endpoints both lie
between them. All intervening endpoints occur in such pairs.
In switching the selection from \(a\) to \(b\), one passes exactly
\(k\) other selected nodes. The half-angle phases in \(w_I\)
cancel and exactly \(k\) sine factors change sign.
Thus \(\epsilon_b/\epsilon_a=(-1)^k\).

The function \(p_*(\theta)=e^{-i(d+5)\theta/2}P(e^{i\theta})\)
is a fixed nonzero constant times a product of real half-angle
sines. The row equation reads
\[
       \epsilon_a|\ell_a|p_*(\theta_a)
              +\epsilon_b|\ell_b|p_*(\theta_b)=0 .
\]
Consequently the number of roots between \(a\) and \(b\) is
congruent to \(k+1\) modulo two. There are exactly \(k+1\)
regions on that side of the chord.

For clarity, assign to each region the number of its roots minus
one. The sum of these integers on the side of any chord away from
the cut is even. Subtract the sums belonging to the maximal
proper subintervals on that side. The remaining integer, for
the single adjacent region, is even. The region at the cut has
the same property since the total sum is \(d+5-(d+1)=4\).
\end{proof}

\subsection{The retained roots and the two changes of weights}

We retain one root from each region and let \(P_f\) be the monic
polynomial of degree \(d+1\) with these roots. By Lemma~\ref{lem:odd} the other four can be
paired within their respective regions. Write
\[
    P=P_f Q_1 Q_2,\qquad Q_j(t)=(t-x_j)(t-y_j),\qquad q_j=x_jy_j.
\]
If \(d=0\), keep any root and pair the others arbitrarily.
When \(x=e^{i\alpha}, y=e^{i\beta}, t=e^{i\theta}\),
\begin{equation}\label{halfang}
 \frac{(t-x)(t-y)}t
       =-4e^{i(\alpha+\beta)/2}
         \sin\frac{\theta-\alpha}2\sin\frac{\theta-\beta}2 .
\end{equation}
Each chord has both \(x_j,y_j\) on the same side. Hence
\(Q_j(t)/t\) has the same argument at the two ends of that
chord. This includes coincident roots.

Start with \(L_0=L\) and obtain \(L_j\) from \(L_{j-1}\)
by multiplying the columns by \(|Q_j(t)|\). Write \(R_j,\mu_j,p_j\)
for the corresponding polynomial, root sum and constant term.
All multipliers are positive, so \eqref{sign} persists.
Removing the two constant phases in each row of \(L(P/t^3)=0\)
gives \(L_2(P_f/t)=0\). The kernel of
\(A\mapsto L_2(A/t)\) in degrees at most \(d+1\) has dimension
two, since the columns of degrees \(1,\ldots,d\) are invertible.
It contains \(zR_2\) and \(R_2^\#\), the latter by conjugating
\(L_2(R_2)=0\). Comparing highest and constant coefficients gives
\begin{equation}\label{retained}
       P_f=zR_2+cR_2^\#,\qquad c=P_f(0),\qquad |c|=1.
\end{equation}
In particular \(\sone(P_f)-\mu_2=-c\ol{p_2}\).
Adding and subtracting the two intermediate means now yields
\begin{equation}\label{sum3}
 \begin{aligned}
 \sone(P)-\mu_0&=S_f+S_1+S_2,\qquad &P(0)&=c q_1q_2,\\
 S_f&=-c\ol{p_2},&
 S_j&=x_j+y_j+\mu_j-\mu_{j-1}\quad (j=1,2).
 \end{aligned}
\end{equation}
The first term has modulus at most one. The remaining task is to
bound a pair together with its change of mean.

\section{The two-point estimate and the coefficient bound}\label{sec6}

Removing a pair changes both the sum of roots and the average
subtracted from it. The triangle inequality would bound the removed
roots by two and leave the entire change of average unaccounted for.
We will vary the roots and the weights together.

Let the rows \(L_o\) satisfy \eqref{sign}. For \(x,y\in\T\) put
\(Q(t)=(t-x)(t-y)\) and \(q=xy\). Suppose \(Q(t)/t\) is nonzero
and has constant argument on the support of each row. Define \(L_n\)
by multiplying every column at \(t\) by \(|Q(t)|\).
We write \(\Prob_o,\Prob_n\) for the probabilities determined by
\(L_o,L_n\), respectively. The corresponding averages are
\(\E_j[X]=\sum_I\Prob_j(I)X(I)\) for \(j=o,n\), where \(o\)
means old and \(n\) means new.
This applies to the two changes in \eqref{sum3}. We will also use
it for arbitrary blocks when \(x=y\) is a nonnode, since then
\(Q(t)/t=-x|t-x|^2\). Write
\begin{equation}\label{SE}
       S=x+y+\mu_n-\mu_o,\qquad E=p_o-q p_n.
\end{equation}
Thus \(E\) is the constant term of \(R_o-Q R_n\).
We first prove \(|S|\le2\).
Keeping one more coefficient in the same calculation will give
\((\re S)^2+|E|^2\le4\).

\subsection{One polynomial division}

Let \(A=Q R_n\) and \(m_j=M-\mu_j\) for \(j=o,n\). Thus
\(m_j\) measures the deviation of the sum \(M\) from its mean
under \(\Prob_j\).
Since \(Q(t)/t\) differs from \(|Q(t)|\) by a constant phase on
each row, \(L_o(A/t)=0\). For any selection \(I\), division by
\(zV_I\) gives
\[
 A(z)=z(z-S+m_o)V_I(z)+z\I_I(A/t)(z)+q p_n\ol Z V_I(z).
\]
Indeed, the first term supplies the two highest coefficients.
The remainder has degree at most \(d\), and the other terms give
its required values on \(I\) and at zero. The interpolation term
has zero mean under the old law by \eqref{onecolumn}. As
\(\ol Z V_I=V_I^\#\), we obtain
\begin{equation}\label{division}
 Q R_n=z(z-S)R_o+z\E_o[m_o V_I]+q p_nR_o^\# .
\end{equation}
When \(d=0\) the interpolation term is absent and this identity is
just \(Q=z(z-x-y)+q\).

To compare the coefficients of \(z^d\) in \eqref{division}, we set
\[
   P_2=\sum_{t\in I}t^2,\qquad v_j=\E_j m_j^2,\qquad
   T=x^2+y^2+\E_nP_2-\E_oP_2 .
\]
The complex moment \(v_j\) has no conjugation.
Since \(z^{-d}V_I=1-M/z+(M^2-P_2)/(2z^2)+O(z^{-3})\),
twice the coefficient of \(z^d\) on the left and right of
\eqref{division} is, respectively,
\[
 \begin{aligned}
 &(S+\mu_o)^2+v_n-x^2-y^2-\E_n P_2,\\
 &\mu_o^2+v_o-\E_o P_2+2S\mu_o-2v_o+2q p_n\ol{p_o}.
 \end{aligned}
\]
Thus
\begin{equation}\label{T}
                  T=S^2-2q p_n\ol{p_o}+v_o+v_n .
\end{equation}

\subsection{A maximum over moving configurations}

Set \(X=\re S,\ Y=\im S\) and
\(\Sigma_j=\E_j(\re m_j)^2,\ \Sigma=\Sigma_o+\Sigma_n\).
We move the nodes and the two points \(x,y\) by the same map
\[
      \phi_r(t)=\frac{t-r}{1-rt},\qquad D_r(t)=|1-rt|,\qquad -1<r<1.
\]
We choose the variation so that the two sets of weights acquire
reciprocal factors before normalization. We multiply the modulus
of each column of \(L_o\) by \(D_r(t)^d\) and use the half-angle
phases of \eqref{sign} at the moving points, moving the cut as well. The cyclic order is preserved, so the signs
in the Vandermonde products and the row phase condition
\eqref{halfang} persist. For two points,
\[
    |\phi_r(t)-\phi_r(s)|
       =\frac{(1-r^2)|t-s|}{D_r(t)D_r(s)} .
\]
In the old law the Vandermonde factor contributes \(D_r(t)^{-(d-1)}\)
per selected point. The two extra distances in the new law contribute
\(D_r(t)^{-2}\) more. Dividing each weight by the sum of the weights
over all selections gives
\begin{equation}\label{motion}
 \begin{aligned}
 \Prob_{o,r}(I)
   &=\frac{\Prob_o(I)\prod_{t\in I}D_r(t)}
           {\displaystyle\sum_J\Prob_o(J)\prod_{t\in J}D_r(t)},\\[4pt]
 \Prob_{n,r}(I)
   &=\frac{\Prob_n(I)\prod_{t\in I}D_r(t)^{-1}}
           {\displaystyle\sum_J\Prob_n(J)\prod_{t\in J}D_r(t)^{-1}}.
 \end{aligned}
\end{equation}

A dot denotes differentiation with respect to \(r\) at \(r=0\).
Since \(\left.\frac{d}{dr}\log D_r(t)\right|_{r=0}=-\re t\),
differentiating the denominators in \eqref{motion} subtracts
the corresponding means. Hence
\[
 \dot t=t^2-1,\qquad
 \dot{\Prob}_o(I)=-\Prob_o(I)\re m_o,\qquad
 \dot{\Prob}_n(I)=\Prob_n(I)\re m_n .
\]
Since \(\dot M=P_2-d\), we have \(\dot X=\re T-2+\Sigma\).
By \eqref{varM},
\(\re v_j=2\Sigma_j-1+|p_j|^2\). Inserting these values into
\eqref{T} leaves
\begin{equation}\label{dotX}
             \dot X=X^2-Y^2-4+|E|^2+3\Sigma .
\end{equation}

\begin{lemma}\label{lem:two}
Under the row phase condition of this section, \(|S|\le2\).
\end{lemma}
\begin{proof}
We fix the number of rows and the labels in each row, allowing the
node positions, the weights and \(x,y\) to vary under the hypotheses
of this section. Each configuration determines the positions of the
nodes and of \(x,y\), together with two probability vectors.
The closure of these data in the product of circles and probability
simplices is compact. Keeping the
probabilities as coordinates avoids dividing by a determinant
when nodes coalesce. Formulas
\eqref{motion} act continuously on the closure and preserve it.
Their derivatives at zero depend continuously on the recorded
data, including data with zero probabilities or coincident labels.
Thus \eqref{dotX} holds on the closure.

We choose a point of this closure at which \(X\) is maximal.
Rotation preserves the probabilities and rotates \(S\), so
\(Y=0\) and \(X\ge0\) at this point.
Both signs of \(r\) are available. Hence
\[
                    0=X^2-4+|E|^2+3\Sigma\ge X^2-4.
\]
Rotating an arbitrary configuration proves the assertion.
\end{proof}

\begin{proof}[Proof of Theorem~\ref{thm1}]
Equation \eqref{sum3} and Lemma~\ref{lem:two} give
\begin{equation}\label{bound5}
                 |\sone(P)-\mu|\le1+2+2=5
\end{equation}
for every reduced system, and Lemma~\ref{lem:split} gives it for
the original system. For each fixed partition admitting a step map
in \(\SHz\), we apply Proposition~\ref{prop:stationarity} with
\(\gamma=0\) to a maximizer of \(\re H\). Thus \(2\re a_2\le5\)
for every such step map. Lemma~\ref{lem:approx} gives \(2r\re a_2(f)\le5\)
for \(f\in\SHz\) and \(0<r<1\). Let \(r\uparrow1\) and rotate
to obtain \(2|a_2|\le5\). The example \eqref{eq1b} proves sharpness.
\end{proof}

\subsection{A joint bound for the sum and the constant term}

To determine when equality holds, we need a bound that also
controls \(E\) as the partition varies. The coefficient of \(z\) in
\eqref{division} provides the additional information.

\begin{lemma}\label{lem:joint}
In the setting of Lemma~\ref{lem:two},
\begin{equation}\label{joint}
                (\re S)^2+|p_o-xy p_n|^2\le4 .
\end{equation}
\end{lemma}

\begin{proof}
To compute the coefficient of \(z\) in \eqref{division}, we introduce
the two moments \(u_j=\E_j[Z m_j]\) and \(w_j=\E_j[Z\ol{m_j}]\).
Since \(V_I'(0)=-Z\ol M\) and
\(V_I^\#(z)=\prod_{t\in I}(1-\bar t z)\), we have
\[
 R_j'(0)=-p_j\ol{\mu_j}-w_j,\qquad (R_j^\#)'(0)=-\ol{\mu_j}.
\]
Differentiate \eqref{division} at zero and use
\(x+y=q\ol{(x+y)}\). This gives
\[
  -q p_n(\ol S+\ol{\mu_o})-q w_n
       =-S p_o+u_o-q p_n\ol{\mu_o}.
\]
In particular,
\begin{equation}\label{uw}
                  u_o+q w_n=S p_o-\ol S q p_n .
\end{equation}
These identities include \(d=0\), when \(R_j=1\) and the centered
moments vanish.

We next differentiate \(E=p_o-q p_n\) along the variation in
\eqref{motion}. To separate the contribution of the moving weights,
we write
\[
 \begin{gathered}
  G=p_o+q p_n,\quad e=|E|,\quad A_j=1-|p_j|^2,\quad A_*=A_o+A_n,\\
  C_j=\E_j[(Z-p_j)\re m_j]=\tfrac12(u_j+w_j),\qquad C_*=C_o+q C_n .
 \end{gathered}
\]
By \eqref{varM}, \(|C_j|\le\sqrt{A_j\Sigma_j}\).
The parallelogram identity and Cauchy--Schwarz therefore give
\begin{equation}\label{GC}
             |G|^2=4-e^2-2A_*,\qquad |C_*|\le\sqrt{A_*\Sigma}.
\end{equation}
Along \eqref{motion}, \(\dot Z/Z=\sum_{t\in I}(t-\bar t)=2i\im M\).
Differentiating the two expectations, including the probabilities,
gives
\[
 \begin{aligned}
 \dot p_o-2ip_o\im\mu_o&=u_o-w_o-C_o=2u_o-3C_o,\\
 \dot p_n-2ip_n\im\mu_n&=u_n-w_n+C_n=2u_n-C_n .
 \end{aligned}
\]
Since \(\dot q=2iq\im(x+y)\), subtraction yields
\[
 \dot E-2iE\im\mu_o
   =2(u_o-q u_n)-3C_o+qC_n-2iYq p_n .
\]
Now \eqref{uw} gives \(u_o-q u_n=S p_o-\ol S q p_n-2qC_n\).
Substituting and using \(2p_o=E+G\) gives
\begin{equation}\label{dotE}
           \dot E-2iE\im\mu_o=2XE+iY(E+G)-3C_* .
\end{equation}

With the labels fixed, we choose a point where \(J=X^2+e^2\)
attains its maximum on the compact closure used in the proof of
Lemma~\ref{lem:two}. For each \(|r|<1\)
the normalizing sums in \eqref{motion} stay positive on this
closure. The two motions, rotation and \eqref{motion}, preserve
the closure for both signs of their parameters. The derivatives
of the moments at zero are continuous in the recorded data.
Thus \eqref{dotX} and \eqref{dotE} hold even at a maximum with
coincident nodes or zero probabilities. This argument is made
separately for each choice of labels.

Under rotation by \(\theta\), the probabilities are unchanged,
\(S\) acquires the factor \(e^{i\theta}\), and \(E\) becomes
\(e^{id\theta}(p_o-e^{2i\theta}q p_n)\).
Differentiating \(J\) in \(\theta\) at zero gives
\[
 0=-2XY+4\im(\ol{p_o}q p_n)=-2XY+2\im(\ol E G).
\]
Thus \(X^2Y^2\le e^2|G|^2\). By \eqref{GC},
\begin{equation}\label{rotstat}
       X^2(e^2-Y^2)\ge e^2(X^2-|G|^2)=e^2(J-4+2A_*).
\end{equation}
For the other motion the term \(2iE\im\mu_o\) in \eqref{dotE}
contributes zero to \(\re(\ol E\dot E)\). Using
\(\im(\ol E G)=XY\), we get
\[
 \begin{aligned}
 \dot J
 &=2X(J-4-Y^2+3\Sigma)+4Xe^2-2Y\im(\ol E G)-6\re(\ol E C_*)\\
 &=2X(J-4)+4X(e^2-Y^2)+6X\Sigma-6\re(\ol E C_*).
 \end{aligned}
\]
Multiply this identity by \(X\) before applying \eqref{rotstat}
and \eqref{GC}. At the maximum,
\[
 \begin{aligned}
 0=X\dot J
 &\ge (2X^2+4e^2)(J-4)+8e^2 A_*+6X^2\Sigma-6|X|e\sqrt{A_*\Sigma}\\
 &=(2X^2+4e^2)(J-4)
      +6\left(|X|\sqrt{\Sigma}-\tfrac12e\sqrt{A_*}\right)^2
      +\tfrac{13}{2}e^2 A_* .
 \end{aligned}
\]
If \(J>4\), the first term is strictly positive. This proves
\eqref{joint} without any lower bound on \(|X|\) or on the distances
between the nodes.
\end{proof}

\begin{proposition}\label{prop1}
Every polynomial system of Section~\ref{sec5} satisfies
\begin{equation}\label{systemgap}
 \left|1+\frac{p}{P(0)}\right|^2
          \le10\big(5-\re(\sone(P)-\mu)\big).
\end{equation}
Consequently every \(f\in\SHz\) satisfies \eqref{eq1c}.
\end{proposition}

\begin{proof}
First take a reduced system in \eqref{sum3}. Put
\(\delta_j=2-\re S_j\) for \(j=1,2\) and
\(\delta_f=1-\re S_f\). These numbers are nonnegative and sum to
\(\delta=5-\re(\sone(P)-\mu_0)\). Lemma~\ref{lem:joint} and
\(S_f=-c\ol{p_2}\) give
\[
 \begin{aligned}
 |p_{j-1}-q_jp_j|^2&\le4-(\re S_j)^2
                  =4\delta_j-\delta_j^2\le4\delta_j,\\
 |p_2+c|^2&=2\delta_f-(1-|p_2|^2)\le2\delta_f .
 \end{aligned}
\]
Since \(P(0)=q_1q_2c\), we have
\[
 p_0+P(0)=(p_0-q_1p_1)+q_1(p_1-q_2p_2)+q_1q_2(p_2+c).
\]
All multipliers have modulus one. Cauchy--Schwarz gives
\[
 |p_0+P(0)|^2
 \le \big(2\sqrt{\delta_1}+2\sqrt{\delta_2}+\sqrt{2\delta_f}\big)^2
 \le (4+4+2)\delta .
\]
This includes the case of no rows. By Lemma~\ref{lem:split},
\(1+p/P(0)\) and \(\delta\) are convex combinations of their
reduced counterparts with the same weights. Cancelling a common
factor preserves the ratio of the constant terms and the
difference of root sums. Convexity of the squared modulus proves
\eqref{systemgap} for every system.

On each fixed partition admitting a step map in \(\SHz\), we
maximize \(J_0=\re H+|1-b|^2/10\) over all such maps. Among the
maximizers we again choose one for which \(\sum_j|v_j|^2\) is largest.
At the chosen map put \(\gamma=(\bar b-1)/5\).
Since \(b=\omega'(0)\), we have \(|\gamma|\le2/5<1\).
For any competitor, subtracting the value at the chosen map gives
\[
       0\ge\Delta J_0
          =\re(\Delta H+\gamma\Delta b)+|\Delta b|^2/10 .
\]
Thus the map maximizes \(\re(H+\gamma b)\). A tie for this
linear objective forces \(\Delta b=0\) and hence a tie for \(J_0\),
so the secondary maximum is retained. By \eqref{reduction},
\(\re(\sone(P)-\mu)=\re H\) and \(1+p/P(0)=1-b\).
Substitution into \eqref{systemgap} gives \(J_0\le5\) for every
admissible map on this partition.
For \(f\in\SHz\) and \(0<r<1\), Lemma~\ref{lem:approx} now gives
\[
           2r\re a_2(f)+\tfrac1{10}|1-2r b_2(f)|^2\le5 .
\]
Letting \(r\uparrow1\) proves \eqref{eq1c}.
\end{proof}

\section{Equality and the analytic derivative}\label{sec7}

Normalize an equality case by \(a_2=5/2\). By \eqref{eq1c},
\(2b_2=1\), so \(\omega'(0)=1\) and \(g'=zh'\). It remains to
determine \(h'\).

Lemma~\ref{lem:approx} approximates an extremal map by step maps.
It does not guarantee that these approximants maximize \(\re H\)
on their respective partitions. To determine \(h'\), we compare
the approximants with maximizers of a perturbed functional.

Fix \(|\zeta|>8\) and recall that \(H=2\ol{a_2}\) and
\(\HH_f(\zeta)=\ol{h'(1/\bar\zeta)}\). On each partition admitting a step map in \(\SHz\), we follow
the rule of Section~\ref{sec3} with the objective
\begin{equation}\label{testobjective}
                    \re\{H+\tau\HH_f(\zeta)\}.
\end{equation}
A choice of the argument of \(\tau\) tests one real projection
of the derivative. The last part of this section shows that four
choices suffice. We first show how a vanishing coefficient
deficit determines the quotient \(P/R\). We then check that the
small perturbation in \eqref{testobjective} preserves this limit
even when the number of nodes tends to infinity.

\subsection{The limit of the root identity}

For a monic mean polynomial \(A\) in Lemma~\ref{lem:kernel}, the
function \(B_A=A^\#/A\) is bounded by one on \(|z|>1\), and
\(B_A(\infty)=\ol{A(0)}\). Schwarz--Pick, applied in the coordinate
\(1/z\), gives
\begin{equation}\label{schur}
    |B_A(z)-\ol{A(0)}|\le
          \frac{1-|A(0)|^2}{|z|-1}.
\end{equation}
This includes the constant case. Thus if \(|A(0)|\to1\), the
left side of \eqref{relative} tends to zero locally uniformly
in the exterior disk. All function limits below are locally uniform
on the indicated sets.

\begin{lemma}\label{lem:fivefactors}
For any sequence of systems as in Section~\ref{sec5}, with no bound
on \(d\), suppose that \(\re(\sone(P)-\mu)\to5\). Then
\begin{equation}\label{fivelimit}
          p/P(0)\longrightarrow-1,\qquad
          P(z)/R(z)\longrightarrow (z-1)^5\qquad (|z|>5).
\end{equation}
\end{lemma}

\begin{proof}
Write \(\delta=5-\re(\sone(P)-\mu)\ge0\). The first limit follows
from \eqref{systemgap}. For the second we will prove directly that
\[
 \left|(z-1)^5\frac{R(z)}{P(z)}-1\right|
          \le 6\sqrt{10\delta}\qquad (|z|\ge5).
\]
We estimate \(R/P\) because it is the quotient that averages
linearly in Lemma~\ref{lem:split}.

We first estimate the factor contributed by one pair of roots.
In the notation of Section~\ref{sec6}, \eqref{division} gives
\begin{equation}\label{onefactor}
 \frac{Q R_n}{R_o}
    =z(z-S)+z\E_o\left[m_o\left(\frac{V_I}{R_o}-1\right)\right]
                    +q p_n B_{R_o}.
\end{equation}
For \(r=|z|>1\) the expectation has modulus at most
\(\sqrt{1-|p_o|^2}/\sqrt{r^2-1}\) by \eqref{varM},
\eqref{relative} and Cauchy--Schwarz. Thus for \(r\ge5\),
Lemma~\ref{lem:two} gives
\begin{equation}\label{pairlower}
  \left|\frac{Q(z)R_n(z)}{R_o(z)}\right|
     \ge r^2-2r-1-\frac{r}{\sqrt{r^2-1}}=:b_*(r)\ge r^2/2 .
\end{equation}
For the last inequality divide by \(r^2\) and evaluate the three
decreasing error terms at \(r=5\).

We also need a bound that improves as \(|p_o|\) approaches one.
For either pair \((Y,A)\) in Lemma~\ref{lem:kernel}, put
\(\alpha=1-|A(0)|^2\). By \eqref{schur},
\[
 1-|B_A(z)|^2\le\alpha+2|B_A(z)-\ol{A(0)}|
        \le\alpha\frac{r+1}{r-1}.
\]
It follows from \eqref{relative} that
\(\|Y(z)/A(z)-1\|_2\le\sqrt{\alpha}/(r-1)\).
Hence the expectation in \eqref{onefactor} is also bounded by
\((1-|p_o|^2)/(r-1)\).

We now combine the two pairs with the retained roots in a reduced
system. Let \(u=\sqrt{10\delta}\), and let
\(\delta_1,\delta_2,\delta_f\) be the three deficits in the proof
of Proposition~\ref{prop1}. Since \(|S_j|\le2\),
\[
 |2-S_j|\le2\sqrt{\delta_j}\le u,\qquad
 |p_{j-1}-q_jp_j|\le 2\sqrt{\delta_j},\qquad
 |p_2+c|\le\sqrt{2\delta_f}.
\]
Starting with \(|c|=1\) and summing backwards gives
\(1-|p_j|\le 2\sqrt{\delta_1}+2\sqrt{\delta_2}+
\sqrt{2\delta_f}\le u\) for \(j=0,1,2\).
In particular \(1-|p_j|^2\le2u\).

By \eqref{retained} we can factor the quotient as
\begin{equation}\label{threefactors}
 \frac{P}{R_0}=T_f T_2 T_1,\qquad
 T_f=z+cB_{R_2},\qquad T_j=\frac{Q_j R_j}{R_{j-1}} .
\end{equation}
By \eqref{schur}, \(|T_f-(z-1)|\le u+2u/(r-1)\).
For a pair, the last term of \eqref{onefactor} satisfies
\[
 |q p_n B_{R_o}-1|
 \le |q p_n-p_o|+|B_{R_o}-\ol{p_o}|+1-|p_o|^2
 \le u+\frac{2u}{r-1}+2u .
\]
Using the improved expectation estimate in \eqref{onefactor} gives
\[
 |T_j-(z-1)^2|
 \le\left(r+3+\frac{2(r+1)}{r-1}\right)u\le (r+6)u
                    \qquad(r\ge5).
\]

Put \(U_f=(z-1)/T_f\), \(U_j=(z-1)^2/T_j\). By \(|T_f|\ge r-1\)
and \eqref{pairlower},
\[
 \begin{array}{ll}
 |U_f|\le3/2, & |U_f-1|\le 3u/8,\\
 |U_j|\le 2(r+1)^2/r^2\le3,\quad&
 |U_j-1|\le2(r+6)u/r^2\le22u/25 .
 \end{array}
\]
Expanding \(U_f U_2 U_1-1=(U_f-1)+U_f(U_2-1)+U_fU_2(U_1-1)\)
bounds its modulus by \((3/8+6\cdot22/25)u\le6u\).

For a general system, we average the estimates for the reduced
systems. Let \(\delta_\nu\) denote their respective deficits.
By Lemma~\ref{lem:split} and \eqref{mixture}, \(R/P\) averages with the same weights
as \(\delta=\sum_\nu\lambda_\nu\delta_\nu\). The claimed bound
follows from
\(\sum_\nu\lambda_\nu\sqrt{\delta_\nu}\le\sqrt{\delta}\).
It holds also for zero deficit. As \(\delta\to0\), the normalized
quotient tends to one uniformly on \(|z|\ge5\). Taking reciprocals
and multiplying by \((z-1)^5\) proves \eqref{fivelimit} locally
uniformly, with no restriction on the number of rows or subsystems.
\end{proof}

\subsection{The extra term in the variation}

Let \(f\) be a maximizer of \eqref{testobjective} on a fixed
partition, chosen as in Section~\ref{sec3}. Then
\(\beta=\tau\HH_f(\zeta)\) satisfies \(|\beta|\le C_\zeta|\tau|\),
where \(C_\zeta\) is independent of the partition.
Indeed, derivative evaluation at an interior point is continuous
in the topology of locally uniform harmonic convergence, and
\(\SHz\) is compact \cite[Theorem~2.3]{CSS1984}.

For a root \(\rho\) of \(C\), the dot below denotes \(\partial_x\)
at \(x=\rho\) as in Lemma~\ref{lem:variation}. By \eqref{exterior}
and \eqref{variation},
\[
 \dot H=-R(\rho)U(\rho),\qquad
 \dot{\HH}_f(\zeta)
   =-\frac{\HH_f(\zeta)R(\rho)}{(\zeta-\rho)R(\zeta)}
                     \E\frac{V_I(\zeta)}{V_I(\rho)} .
\]
Define
\begin{equation}\label{pertF}
 \begin{aligned}
  F(z)&=zR(z)U(z)\left(1+\frac{\beta}{\zeta-z}K(z)\right),\\
  K(z)&=\frac{\E[V_I(\zeta)/V_I(z)]}{R(\zeta)U(z)}
         =\frac{R_{c,\zeta}(z)}{R_c(z)},\\
  R_{c,\zeta}(z)&=\E\left[\frac{V_I(\zeta)}{R(\zeta)}
                                      \frac{D_1(z)}{V_I(z)}\right] .
 \end{aligned}
\end{equation}
The last polynomial is monic of degree \(N-d\), since
\(\E V_I(\zeta)=R(\zeta)\ne0\).
Along \(x=\rho e^{is}\) the derivative of \eqref{testobjective}
at \(s=0\) is \(\re(i\rho(\dot H+\tau\dot{\HH}_f(\zeta)))=\im F(\rho)\).
Thus \(F\) is real at all roots of \(C\). This first variation
is taken with the partition fixed. The interval of admissible
variations may depend on the partition.

For \(d>0\), averaging \eqref{resolvent} gives
\[
 \frac{\E[V_I(\zeta)/V_I(z)]}{\zeta-z}
                  =\frac{1}{\zeta-z}+(\I v_z)(\zeta).
\]
Both \(U(z)\) and \((\I v_z)(\zeta)\) are linear combinations
of the \(L_B(v_z)\) with coefficients independent of \(z\).
Consequently the only circular poles of \(F\) are at most simple,
with residues of the form \eqref{residueform}. This proves
\eqref{rowP} for \(\RP_F\) in \eqref{stationaryP}. Only the exact
row identity is needed here. For \(d=0\) it is vacuous.

\begin{lemma}\label{lem:K}
For every maximizer \(f\) chosen as above,
\begin{equation}\label{Kestimate}
        |K(z)|\le4,\qquad
        |R_{c,\zeta}^\#(z)/R_c(z)|\le4\qquad (|z|\ge1).
\end{equation}
\end{lemma}

\begin{proof}
Fix a nonnode \(w\in\T\). Temporarily multiply each column by
\(|t-w|^{-2}\), and denote this law and its mean polynomial by
tildes. Positive column multipliers preserve \eqref{sign}.
The change \(x=y=w\) restores the original law, since
\((t-w)^2/t=-w|t-w|^2\). More precisely,
\[
  \Prob(I)=\frac{|V_I(w)|^2}{\widetilde{\E}|V_I(w)|^2}
                                \widetilde{\Prob}(I),\qquad
  R(\zeta)K(w)=
       \frac{\widetilde{\E}[V_I(\zeta)\ol{V_I(w)}]}
            {\ol{\widetilde R(w)}} .
\]
Every inner block has at least two nodes, so \(\widetilde R(w)\ne0\)
by Lemma~\ref{lem:kernel}. The same holds for \(d=0\), when
\(\widetilde R=1\). Apply \eqref{crosskernel} to the tilde law
at \(\zeta,w\), using \(V_I^\#(w)=w^d\ol{V_I(w)}\). We obtain
\[
 R(\zeta)K(w)=
 \frac{\zeta\widetilde R(\zeta)-
       w\,\widetilde R(w)\widetilde R^\#(\zeta)/\widetilde R^\#(w)}
      {\zeta-w} .
\]
The quotient \(\widetilde R(w)/\widetilde R^\#(w)\) has modulus
one, however small \(|\widetilde R(w)|\) may be. Writing
\(r=|\zeta|>8\), use \(|\widetilde R^\#(\zeta)|\le
|\widetilde R(\zeta)|\) and \eqref{pairlower} for \(x=y=w\).
It follows that
\[
 |K(w)|\le\frac{r+1}{|\zeta-w|}
                \frac{|\widetilde R(\zeta)|}{|R(\zeta)|}
       \le\frac{(r+1)|\zeta-w|}{b_*(r)}
       \le2(1+1/r)^2<4 .
\]
The bound is independent of \(w\) and of the partition. Since \(R_c\)
has no zeros on \(|z|\ge1\), the polynomial quotient in
\eqref{pertF} is continuous at the nodes. On \(\T\) the two
quotients in \eqref{Kestimate} have the same modulus. Both are
holomorphic in the exterior, including infinity, since the
numerators have degree at most \(N-d=\deg R_c\).
The maximum principle proves both bounds.
\end{proof}

\subsection{Separating the two additional roots}

To return to the systems of Section~\ref{sec5} we have to remove
the two poles introduced by the derivative evaluation and its
reflection. The following argument keeps track of both the roots
and the block equations.

\begin{lemma}\label{lem:outlier}
Let \(a=1/\bar\zeta\). For sufficiently small \(|\tau|\), there
exist a point \(\zeta'\), its reflection \(a'=1/\ol{\zeta'}\)
and a monic polynomial \(P\) of degree \(d+5\) with all its roots
on the circle such that \(\zeta'\to\zeta\) uniformly over all
partitions as \(\tau\to0\) and
\begin{equation}\label{tilt}
 \begin{aligned}
   \RP_F(z)&=P(z)\frac{(z-\zeta')(z-a')}{(z-\zeta)(z-a)},\\
   L'(P/t^3)&=0,\qquad
   L'=L\,\operatorname{diag}_{t\in\mathcal N}
                  \left|\frac{t-a'}{t-a}\right|^2 .
 \end{aligned}
\end{equation}
\end{lemma}

\begin{proof}
Put \(B(z)=(z-\zeta)(1-\bar\zeta z)\), so \(B^\#=B\), and set
\[
 M_*(z)=B(z)zD_1(z)F(z)
       =(1-\bar\zeta z)z^2 R(z)
          \big((z-\zeta)R_c(z)-\beta R_{c,\zeta}(z)\big).
\]
The degree is \(N+4\) and the leading coefficient is \(-\bar\zeta\).
Reflecting in this degree gives \(M_*^\#=BzD_1^\# F^*\).
Since \(D_1^\#=D_1/D_1(0)\), we have
\begin{equation}\label{clear}
       B\RP_F=\frac{D_0}{C}\,J_*,\qquad
       J_*=M_*-D_1(0)M_*^\# .
\end{equation}
As \(M_*(0)=0\), \(J_*\) also has degree \(N+4\) and leading
coefficient \(-\bar\zeta\).

We first count the roots of \(J_*\) on \(\T\) by computing
the winding number of \(M_*/M_*^\#\). Let \(r=|\zeta|>8\).
Since \(|\beta|\le C_\zeta|\tau|\), we can choose \(|\tau|\)
small enough that \(5|\beta|<1\) for every partition. On \(\T\) we have
\(|\beta R_{c,\zeta}|\le4|\beta||R_c|<|(z-\zeta)R_c|\).
By Rouch\'e's theorem the expression in parentheses in \(M_*\)
has \(N-d\) roots in \(\D\) and none on \(\T\).
Together with the factors \(1-\bar\zeta z,z^2,R\), this gives
\(N+3\) roots inside and one outside, counted with multiplicity.

On \(\T\) we have \(M_*^\#(t)=t^{N+4}\ol{M_*(t)}\).
Thus the circle map \(M_*/M_*^\#\) has winding number
\(2(N+3)-(N+4)=N+2\). Start a continuous argument at a point
where the quotient differs from \(D_1(0)\). Between its initial
and final values lie \(N+2\) distinct lifts of the argument
of \(D_1(0)\), each attained at an interior parameter value.
Hence \(J_*\) has at least \(N+2\) distinct circular roots.

To locate the two remaining roots, we look first in the disk
\(|z-\zeta|\le1\), where \(R R_c\) has no zeros.
With \(B_R=R^\#/R\) and \(B_{R_c}=R_c^\#/R_c\), expansion of
\eqref{clear} gives
\begin{equation}\label{rootR}
 \frac{J_*}{R R_c}
  =B(z)\big(z^2-D_1(0)B_R B_{R_c}\big)+\mathcal E(z),
\end{equation}
where
\[
 \mathcal E(z)=-\beta z^2(1-\bar\zeta z)K(z)
      +D_1(0)\bar\beta\,z(z-\zeta)B_R(z)
                         \frac{R_{c,\zeta}^\#(z)}{R_c(z)} .
\]
Put \(s=|z|\ge r-1>7\). The factor
\(A(z)=(1-\bar\zeta z)(z^2-D_1(0)B_R B_{R_c})\)
has modulus at least \((rs-1)(s^2-1)>0\). By Lemma~\ref{lem:K},
\[
 \left|\frac{\mathcal E(z)}{A(z)}\right|
 \le4|\beta|\frac{s^2+s/(rs-1)}{s^2-1}
 \le4|\beta|\frac{s^2+1}{s^2-1}\le5|\beta| .
\]
By \eqref{rootR}, \(J_* /(R R_c A)=z-\zeta+\mathcal E/A\) has just one root
\(\zeta'\) in this disk by Rouch\'e's theorem on its boundary.
Evaluating at the root gives a uniform displacement estimate.
The identity \(J_*^\#=-\ol{D_1(0)}J_*\) gives the root
\(a'=1/\ol{\zeta'}\), with
\[
 |\zeta'-\zeta|\le5|\beta|,\qquad
 |a'-a|=\frac{|\zeta'-\zeta|}{|\zeta'||\zeta|}
              \le\frac{5|\beta|}{r(r-1)} .
\]

These roots account for the full degree of \(J_*\). We now derive
the row equations for the polynomial that remains after cancellation.
The roots of \(C\)
are simple, avoid \(D_0\), and are removable points of \(\RP_F\)
by stationarity. Thus \(C\) divides \(J_*\) by \eqref{clear}.
The polynomial
\[
 P(z)=\frac{D_0(z)J_*(z)}
             {-\bar\zeta\,C(z)(z-\zeta')(z-a')}
\]
is monic, has degree \((n-N)+(N+4)-(n-d-3)-2=d+5\), and has
only circular roots. Since \(B(z)=-\bar\zeta(z-\zeta)(z-a)\),
this proves the first part of \eqref{tilt}, also when \(\beta=0\).
For \(t\in\T\), \(t-\zeta=-\zeta t\,\ol{(t-a)}\), whence
\[
      \frac{(t-\zeta')(t-a')}{(t-\zeta)(t-a)}
        =\frac{\zeta'}{\zeta}\left|\frac{t-a'}{t-a}\right|^2 .
\]
Dropping the common nonzero scalar in \eqref{rowP} gives
the second part of \eqref{tilt}.
\end{proof}

\subsection{A small weight change, uniformly in the number of nodes}

The ratio of the two weights in \eqref{tilt} is close to one
at each node, but multiplying \(d\) such estimates would give
an error growing with \(d\). We instead compare the square roots of
the probabilities. The key observation is that, up to normalization,
they are the moduli of a single vector-valued analytic function
evaluated at \(a\) and \(a'\).

\begin{lemma}\label{lem:weights}
Let \(R_{\rm new},\mu_{\rm new},p_{\rm new}\) correspond to \(L'\)
in \eqref{tilt}. As \(|a'-a|\to0\) with \(|a|,|a'|\le1/3\),
\begin{equation}\label{weightlimit}
 \mu_{\rm new}-\mu=o(1),\qquad p_{\rm new}-p=o(1),\qquad
 \frac{R_{\rm new}(z)}{R(z)}=1+o(1)\quad (|z|>1).
\end{equation}
The bounds are independent of the partition, and the last limit
is locally uniform in \(z\) for \(|z|>1\).
\end{lemma}

\begin{proof}
Multiplying each column of \(L\) by \(|t-a|^{-2}\) gives a
reference probability distribution \(\widehat{\Prob}\). We write
\(\widehat{\E}\) for its weighted average. The original and new laws
have densities proportional to \(|V_I(a)|^2,|V_I(a')|^2\) relative
to this law. Indeed, the corresponding column factors are
\(|t-a|^2,|t-a'|^2\) and each node in a selection occurs once.

To compare the square roots of the two densities, we define
\(Y(u)\) in \(L^2(\widehat{\Prob})\) by
\[
             Y(u)=\frac{V_I^\#(u)}{\widehat R^\#(u)},
             \qquad \widehat R=\widehat{\E}V_I .
\]
This is analytic on \(\D\) by Lemma~\ref{lem:kernel} and has mean
one. For \(u\ne0\) it is the conjugate of \(V_I/\widehat R\) at
\(1/\bar u\). By \eqref{relative}, with \(Y(0)=1\),
\[
          1\le\|Y(u)\|_2^2\le\frac{1}{1-|u|^2}
                      \qquad (|u|\le1/2).
\]
For \(|u|\le1/3\), the circle of radius \(1/6\) about \(u\)
lies in \(|v|\le1/2\). Cauchy's formula on this circle, taking the
norm inside the integral, gives \(\|Y'(u)\|_2\le6(2/\sqrt3)=4\sqrt3\).

Since \(|V_I^\#|=|V_I|\), the square roots of the densities are
\(|Y(a)|/\|Y(a)\|_2\) and \(|Y(a')|/\|Y(a')\|_2\).
Taking componentwise moduli is contractive. Normalization is
also contractive for vectors of norms at least one, since for
unit vectors \(v,w\) and \(s,t\ge1\),
\[
             \|sv-tw\|^2=(s-t)^2+st\|v-w\|^2 .
\]
Integrating the derivative on the segment from \(a\) to \(a'\)
therefore gives
\[
 h_0:=\left(\sum_I
    \big(\sqrt{\Prob_{\rm new}(I)}-\sqrt{\Prob(I)}\big)^2\right)^{1/2}
    \le\|Y(a')-Y(a)\|_2\le4\sqrt3\,|a'-a|.
\]

This estimate controls the change in a mean independently of the
number of selections. For a random variable \(Y_0\) on the selections,
let \(b,b'\) be its two means and \(\sigma,\sigma'\) its two standard
deviations. Replacing \(Y_0\) by \(Y_0-b\) leaves the difference
of the means unchanged. Factoring
the difference of probabilities as a difference of squares and
applying Cauchy--Schwarz gives
\[
 \begin{aligned}
 |b'-b|&\le h_0\big(\|Y_0-b\|_{L^2(\Prob)}
                  +\|Y_0-b\|_{L^2(\Prob_{\rm new})}\big)\\
       &\le h_0(\sigma+\sigma'+|b'-b|).
 \end{aligned}
\]
For \(Y_0=M,Z\), \eqref{varM} bounds both standard deviations by
one, so \(\max\{|\mu_{\rm new}-\mu|,|p_{\rm new}-p|\}
\le 2h_0/(1-h_0)\) when \(h_0<1\).

Fix \(\rho>1\), put \(k=(\rho^2-1)^{-1/2}\) and take
\(Y_0=V_I(z)\) with \(|z|\ge\rho\).
By \eqref{relative}, \(\sigma\le k|R(z)|\) and
\(\sigma'\le k|R_{\rm new}(z)|\). With
\(D_z=|R_{\rm new}(z)/R(z)-1|\) we obtain
\[
 (1-h_0)D_z\le k h_0(2+D_z),\qquad
 D_z\le\frac{2k h_0}{1-(1+k)h_0}\quad\text{if }(1+k)h_0<1 .
\]
The smallness threshold depends only on \(\rho\). These estimates
prove \eqref{weightlimit}.
\end{proof}

\subsection{Recovering the derivative of every extremal}

\begin{proposition}\label{prop:limit}
Suppose that \(\tau\to0\) and that for each \(\tau\) the map
\(f\) maximizes \eqref{testobjective} on a partition that may
depend on \(\tau\). Assume that \(f\) is chosen according to
Section~\ref{sec3}. If \(\re H\to5\), then
\[
             \HH_f(\zeta)\ \longrightarrow\
                        \frac{\zeta^3(\zeta+1)}{(\zeta-1)^4}.
\]
\end{proposition}

\begin{proof}
Fix \(|\zeta|>8\). Put \(\epsilon_*=5-\re H+|\tau|\), which
is nonnegative by Theorem~\ref{thm1} and tends to zero.
We first compare coefficients for a fixed partition. Since
\(RU=1+O(z^{-2})\) at infinity and \(K(\infty)=1\),
\eqref{pertF} gives \(F(z)=z-\beta+O(z^{-1})\).
Also \(F(0)=0\), as is seen by writing
\[
 F(z)=\frac{zR(z)}{D_1(z)}
             \left(R_c(z)+\frac{\beta}{\zeta-z}R_{c,\zeta}(z)\right).
\]
Thus \(F^*(\infty)=0\). In the expansion of
\(z^{-(d+5)}\RP_F(z)\) at infinity, the coefficient of \(z^{-1}\)
is \(-H-\mu-\beta\) by \eqref{Hp} and \eqref{stationaryP}.
By \eqref{tilt} it is also \(-\sone(P)-(\zeta'+a'-\zeta-a)\).
Consequently
\[
 \sone(P)-\mu_{\rm new}
     =H+\beta-(\zeta'+a'-\zeta-a)+\mu-\mu_{\rm new}.
\]
This exact identity avoids the need for a bound on the Laurent
remainders that is uniform over the partitions.

The positive multipliers in \(L'\) preserve \eqref{sign} and the
noncrossing supports. Thus \eqref{bound5} applies to \(L',P\).
Lemmas~\ref{lem:outlier} and~\ref{lem:weights} give
\[
 \begin{aligned}
 0\le\delta'&:=5-\re(\sone(P)-\mu_{\rm new})\\
 &\le 5-\re H+|\beta|+|\zeta'-\zeta|+|a'-a|+|\mu-\mu_{\rm new}|\\
 &\le 5-\re H+C'_\zeta|\tau|=O_\zeta(\epsilon_*).
 \end{aligned}
\]
Here \(|a|,|a'|\le1/3\) for all sufficiently small \(|\tau|\).
Let \(K_1\) be any compact subset of \(\{|z|>5\}\setminus\{\zeta\}\).
Constants below may depend on \(K_1,\zeta\) only. By
\eqref{systemgap}, \(1-|p_{\rm new}|\le\sqrt{10\delta'}\).
The proof of Lemma~\ref{lem:fivefactors} gives
\(P/R_{\rm new}=(z-1)^5(1+O(\sqrt{\delta'}))\) on \(K_1\).
In \eqref{tilt} the rational multiplier is \(1+O(|\tau|)\) there,
and \eqref{weightlimit} gives \(R_{\rm new}/R=1+O(|\tau|)\)
by the explicit bounds in its proof. Hence
\begin{equation}\label{pertlimit}
      1-|p|^2=O(\sqrt{\epsilon_*}),\qquad
      \frac{\RP_F(z)}{R(z)}=(z-1)^5\big(1+O(\sqrt{\epsilon_*})\big).
\end{equation}

To estimate the reflected terms in \eqref{stationaryP}, we use
\(R_c(0)=D_1(0)\bar p\) together with \eqref{schur}. This gives
\[
 B_R=\bar p+O(\sqrt{\epsilon_*}),\quad
 B_{R_c}=\ol{D_1(0)}p+O(\sqrt{\epsilon_*}),\quad
 D_1(0)B_R B_{R_c}=1+O(\sqrt{\epsilon_*}).
\]
To control \(RU\), use the two random variables
\(Y_1=V_I/R\) and \(Y_2=(D_1/V_I)/R_c\) under the same law.
They have mean one and their product is the constant \(1/(RU)\).
The improved bound following \eqref{pairlower} therefore gives
\[
 \left|\frac1{RU}-1\right|
  =|\E[(Y_1-1)(Y_2-1)]|
  \le \frac{1-|p|^2}{(|z|-1)^2} .
\]
Thus \(RU=1+O(\sqrt{\epsilon_*})\). By \eqref{pertF} and
\eqref{Kestimate}, \(F(z)=z+O(\sqrt{\epsilon_*})\) on \(K_1\).
Reflecting the polynomial expression for \(F\) above gives
\[
 F^*(z)=\frac{RU}{z}\,D_1(0)B_R
     \left(B_{R_c}+
     \frac{\bar\beta z}{\bar\zeta z-1}\frac{R_{c,\zeta}^\#}{R_c}\right)
     =\frac1z+O(\sqrt{\epsilon_*}) .
\]
Since \((z-1)^5\) is bounded away from zero on \(K_1\),
\eqref{exterior}, \eqref{stationaryP} and \eqref{pertlimit} give
\[
  \HH_f(z)=\frac{z^4(F(z)-F^*(z))}{\RP_F(z)/R(z)}
        =\frac{z^3(z+1)}{(z-1)^4}+O(\sqrt{\epsilon_*}) .
\]
Take \(K_1=\{|z-\zeta|=1\}\). Although the auxiliary expression
can have cancellations near \(\zeta\), \(\HH_f\) and the limiting
function are holomorphic on a neighborhood of the closed disk it
bounds. The maximum principle for their difference gives the
same estimate at \(\zeta\), with constant depending only on \(\zeta\).
\end{proof}

\begin{proof}[Proof of Corollary~\ref{thm2}]
Rotate \(f\) so that \(a_2(f)=5/2\). Then \(H(f)=5\), and
\eqref{eq1c} gives \(2b_2(f)=1\), so \(g'=zh'\) by Schwarz's
lemma. Fix \(|\zeta|>8\) and \(v\in\T\). Put \(\tau=\epsilon v\)
with \(0<\epsilon<1\).

By Lemma~\ref{lem:approx} choose a step map \(s_\epsilon\in\SHz\)
whose \(H\) and \(\HH(\zeta)\) differ from those of \(f\) by at
most \(\epsilon^2\) each. For \(H\) this follows also by Cauchy's
formula for the first derivative of \(h'\) at zero. On the same
partition as \(s_\epsilon\), we choose a maximizer \(f_\epsilon\)
of \eqref{testobjective} as in Section~\ref{sec3}.
Comparison with \(s_\epsilon\) gives
\[
 \epsilon\re\big(v(\HH_{f_\epsilon}(\zeta)-\HH_f(\zeta))\big)
       \ge 5-\re H(f_\epsilon)-\epsilon^2(1+\epsilon).
\]
By Theorem~\ref{thm1} and the uniform bound
\(|\HH(\zeta)|\le C_\zeta\) used above,
\[
       0\le5-\re H(f_\epsilon)
          \le 2C_\zeta\epsilon+\epsilon^2(1+\epsilon).
\]
Hence Proposition~\ref{prop:limit} applies. Dropping the nonnegative
deficit in the comparison, dividing by \(\epsilon\) and passing
to the limit yields
\[
    \re\big(v\HH_f(\zeta)\big)\le
       \re\left(v\frac{\zeta^3(\zeta+1)}{(\zeta-1)^4}\right).
\]
For \(v=1,-1,i,-i\) the maximizers may differ, but the limit
on the right is determined by the same complex number. Thus
\(\HH_f(\zeta)=\zeta^3(\zeta+1)/(\zeta-1)^4\).
Reflection gives \(h'(z)=(1+z)/(1-z)^4\) on \(0<|z|<1/8\)
and the identity theorem extends this to \(\D\). Together with
\(g'=zh'\) and the normalization at zero, this gives \(f=\K\).
Undoing the rotation proves the assertion. The converse follows
from \eqref{eq1b} and the coefficient rotation rule.
\end{proof}

\section{Order, covering and convexity}\label{sec8}

We use two normalizations from the theory of affine and linear
invariant families \cite{SS1990,D2004,CHM2017}. Their explicit
formulas will also fix the conjugations in the estimates below.

\subsection{Order under real affine changes}
We write
\[
  \alpha=\sup_{f\in\SH}|a_2(f)|,\qquad
  \alpha_0=\sup_{f\in\SHz}|a_2(f)|.
\]
The first number is the order of \(\SH\). The second is the order
with the additional normalization \(b_1=0\). For the relation between
the two normalizations see \cite{SS1990,CHM2017}. The next result
includes the case \(n=2\) of \cite[Problem~3.2(g)]{BL2010}.

\begin{corollary}\label{cor1}
For \(f\in\SH\) as in \eqref{eq1a} with \(b_1=\beta\),
\[
       |a_2|\le\frac{5+|\beta|}{2},\qquad
       |b_2|\le\frac{1+5|\beta|}{2}.
\]
For each \(\beta\in\D\) both bounds are sharp simultaneously.
In particular, \(\alpha_0=5/2\) and \(\alpha=3\), the latter
supremum being unattained in \(\SH\).
\end{corollary}

\begin{proof}
The maps
\[
 F=\frac{f-\overline\beta\,\overline f}{1-|\beta|^2},
 \qquad f=F+\overline\beta\,\overline F
\]
are related by an orientation-preserving real-linear change in the
range, and \(F\in\SHz\). If \(A_2,B_2\) are its coefficients, then
\(a_2=A_2+\overline\beta B_2\) and \(b_2=B_2+\beta A_2\).
Apply Theorem~\ref{thm1} and Schwarz's lemma. For sharpness take
\(F=\mathcal{K}_\theta\) with \(\beta=|\beta|e^{2i\theta}\). Letting
\(|\beta|\uparrow1\) proves the assertion about \(\alpha\).
\end{proof}

\subsection{Change of base point}
For a sense-preserving harmonic mapping the harmonic pre-Schwarzian
derivative and the associated order function are
\cite{HM2015,AHS2022}
\[
 \mathcal P_f=(\log J_f)_z
   =\frac{h''}{h'}-\frac{\overline\omega\,\omega'}{1-|\omega|^2},
 \qquad
 \mathcal A_f(z)=\frac{1-|z|^2}{2}\mathcal P_f(z)-\bar z.
\]
Multiplication of the Jacobian by a positive constant leaves both
unchanged. In particular, they are invariant under postcomposition
by an orientation-preserving real affine map. We use the seminorm
\(\|\mathcal P_f\|=\sup_{z\in\D}(1-|z|^2)|\mathcal P_f(z)|\).

\begin{corollary}\label{cor2}
For every \(f\in\SH\),
\begin{equation}\label{eq8a}
 |\mathcal A_f(z)|\le\frac52,\qquad
 \|\mathcal P_f\|\le7,\qquad
 \sup_{z\in\D}(1-|z|^2)\left|\frac{h''(z)}{h'(z)}\right|\le8.
\end{equation}
All three constants are sharp.
\end{corollary}

\begin{proof}
Fix \(\zeta\in\D\), put \(\sigma=1-|\zeta|^2\),
\(\nu=\omega(\zeta)\), and let
\(T(u)=(\zeta+u)/(1+\bar\zeta u)\).
Write \(H_0=h\circ T-h(\zeta)\) and \(G_0=g\circ T-g(\zeta)\).
Normalize \(f\circ T\) by subtracting its value at zero and applying
the inverse of its real differential there. This gives
\(F=H+\ol G\in\SHz\) with
\begin{equation}\label{eq8b}
 H=\frac{H_0-\bar\nu G_0}{\sigma h'(\zeta)(1-|\nu|^2)},\qquad
 G=\frac{G_0-\nu H_0}{\sigma\ol{h'(\zeta)}(1-|\nu|^2)} .
\end{equation}
For a normalized map in \(\SHz\), \(H''(0)=(\log J_F)_z(0)\).
Since \(J_F=J_f(T)|T'|^2/J_{f\circ T}(0)\), the chain rule gives
the first of the following identities. Differentiating \(G\) in
\eqref{eq8b} gives the second.
\[
 A:=\tfrac12 H''(0)=\mathcal A_f(\zeta),\qquad
 B:=\tfrac12 G''(0)=
 \frac{\sigma h'(\zeta)\omega'(\zeta)}
      {2\ol{h'(\zeta)}(1-|\nu|^2)} .
\]
Thus, \(|A|\le5/2\) by Theorem~\ref{thm1} and \(|B|\le1/2\).
The first estimate gives \(\sigma|\mathcal P_f(\zeta)|\le5+2|\zeta|\).
By Schwarz--Pick, the contribution of the dilatation term to
\(\sigma|h''(\zeta)/h'(\zeta)|\) is at most \(|\nu|\).
For \(\mathcal{K}\) and \(-1<t<1\),
\begin{equation}\label{eq8c}
 (1-t^2)\mathcal P_{\mathcal{K}}(t)=5+2t,\qquad
 (1-t^2)h_{\mathcal{K}}''(t)/h_{\mathcal{K}}'(t)=5+3t .
\end{equation}
These identities give sharpness, taking \(t\uparrow1\) for the
last two constants.
\end{proof}

\subsection{Distortion, growth and covering}
Let \(\Lambda_f=|h'|+|g'|\) and \(\lambda_f=|h'|-|g'|\).
These are the maximum and the minimum of \(|Df(z)v|\) over unit
vectors \(v\), by the formula \(Df(z)v=h'(z)v+\overline{g'(z)v}\).
Write
\[
 s(r)=\frac{1+r}{1-r},\qquad 0\le r<1 .
\]
For the relation between order and Jacobian bounds see
\cite{SKSS2011}. We integrate Corollary~\ref{cor2} explicitly,
as the proof of Corollary~\ref{thm3} will require a strict lower
bound along the initial part of each radius.

\begin{corollary}\label{cor3}
Let \(r=|z|\), \(s=s(r)\). For \(f\in\SH\),
\begin{equation}\label{eq8d}
 \frac{s^{-5}}{(1-r^2)^2}\le\frac{J_f(z)}{J_f(0)}
                       \le\frac{s^5}{(1-r^2)^2}.
\end{equation}
If \(f\in\SHz\), then
\begin{align}
 \frac{s^{-3}}{1-r^2}&\le\lambda_f(z)\le\Lambda_f(z)
                            \le\frac{s^3}{1-r^2},\label{eq8e}\\
 |h'(z)|&\le\frac{1+r}{(1-r)^4},\qquad
 |g'(z)|\le\frac{r(1+r)}{(1-r)^4},\label{eq8f}\\
 \frac{1-s^{-3}}6&\le |f(z)|\le\frac{s^3-1}6.\label{eq8g}
\end{align}
All outer bounds are sharp at each radius.
\end{corollary}

\begin{proof}
For \(z=re^{it}\) the radial derivative of \(\log J_f\) is
\(2\re (e^{it}\mathcal P_f(z))\). It follows from \eqref{eq8a} that
\[
 \frac{4r-10}{1-r^2}\le\frac{\partial}{\partial r}\log J_f(re^{it})
                  \le\frac{4r+10}{1-r^2}.
\]
Integration proves \eqref{eq8d}. If \(b_1=0\), we have \(J_f(0)=1\),
\(\Lambda_f\lambda_f=J_f\), and
\(\Lambda_f/\lambda_f=(1+|\omega|)/(1-|\omega|)\le s\).
These imply \eqref{eq8e}. From \(|h'|^2=J_f/(1-|\omega|^2)\) and
\(|\omega|\le r\) we obtain \eqref{eq8f}.

Integrating the upper bound for \(\Lambda_f\) along a radius gives
the upper bound in \eqref{eq8g}. For the lower bound fix \(0<r<1\)
and put \(m(r)=\min_{|z|=r}|f(z)|\). The segment from zero to a
point \(w\) of \(f(r\T)\) with \(|w|=m(r)\) lies in \(f(r\D)\)
except for its final point, since the boundary is \(f(r\T)\).
Its inverse image \(\gamma\) is a smooth arc from zero to \(r\T\).
Writing \(l(x)=s(x)^{-3}/(1-x^2)\), we obtain
\begin{equation}\label{eq8h}
 m(r)\ge\int_\gamma\lambda_f(z)\,|\dd z|
       \ge\int_\gamma l(|z|)\,|\dd z|
       \ge\int_0^r l(x)\,\dd x=\frac{1-s(r)^{-3}}6 .
\end{equation}
For the last inequality apply the chain rule to a primitive of \(l\)
composed with distance from zero along \(\gamma\). No monotonicity
of that distance is needed. The values of \(\mathcal{K}\) and its differential
at \(r\) and \(-r\) give the upper and lower bounds, respectively.
\end{proof}

\begin{proof}[Proof of Corollary~\ref{thm3}]
With \(m(r)\) and \(l\) as above, the domains \(f(r\D)\) increase
to \(f(\D)\), so
\(d_f(0)=\lim_{r\uparrow1}m(r)\). Indeed, any smaller closed disk
centered at zero in the image is compactly contained in some
\(f(r\D)\). Now \eqref{eq8h} gives \(d_f(0)\ge1/6\).

Suppose that \(f\) is not a rotation of \(\mathcal{K}\) in the normalization
of Corollary~\ref{thm2}. Then \(|\mathcal A_f(0)|=|a_2|<5/2\).
There exist \(\epsilon>0\) and \(0<r_0<1\) such that
\(|\mathcal A_f|\le5/2-\epsilon\) on \(|z|\le r_0\).
In the lower radial differential inequality for \(\log J_f\)
this adds \(4\epsilon/(1-r^2)\) on \([0,r_0]\).
For \(r\ge r_0\) the lower bound for \(\lambda_f\) in
\eqref{eq8e} is therefore multiplied by at least
\[
 c=\exp\left(2\epsilon\int_0^{r_0}\frac{\dd x}{1-x^2}\right)>1.
\]
Using \eqref{eq8h} with the improved bound adds at least
\((c-1)\int_{r_0}^1 l(x)\,\dd x>0\) in the limit.
Finally, \eqref{eq1b} gives \(d_{\mathcal{K}_\theta}(0)=1/6\).
\end{proof}

\begin{corollary}\label{cor4}
For each \(\beta\in\D\), the Koebe radius of the class of
\(f\in\SH\) with \(b_1=\beta\) is \((1-|\beta|)/6\).
\end{corollary}

\begin{proof}
The least stretching factor of \(w\mapsto w+\bar\beta\bar w\)
is \(1-|\beta|\). Apply Corollary~\ref{thm3} to \(F\) in the proof
of Corollary~\ref{cor1}. For \(F=\mathcal{K}_\theta\) the endpoint of the
omitted ray is \(-e^{-i\theta}/6\). Taking
\(\beta=-|\beta|e^{2i\theta}\) puts that endpoint in the direction
of least stretching.
\end{proof}

\subsection{Turning of the image circles}

\begin{proof}[Proof of Corollary~\ref{thm4}]
Let \(\zeta=re^{it}\) with \(0<r<1\), and use the fixed affine
normalization \eqref{eq8b} at \(\zeta\). For a regular planar curve
\(\gamma\), the derivative of its tangent angle is
\(\im (\gamma''/\gamma')=\det(\gamma',\gamma'')/|\gamma'|^2\).
Under an orientation-preserving real affine change of coordinates
the determinant is multiplied by a positive constant. Thus, the sign
of the angle derivative is preserved.

The advantage of \eqref{eq8b} is that the first differential of
\(F\) at zero is the identity. The transformed curve is \(F(u(\theta))\),
where
\[
 u(\theta)=\frac{re^{i\theta}-\zeta}{1-\bar\zeta re^{i\theta}},
 \qquad u(t)=0,\qquad
 u'(t)=\frac{i\zeta}{1-r^2},\qquad
 u''(t)=-\frac{\zeta(1+r^2)}{(1-r^2)^2}.
\]
Using \(F(u)=u+Au^2+\overline{Bu^2}+O(|u|^3)\), we get
\[
 \left.\im \left(\frac{(F\circ u)''}{(F\circ u)'}\right)\right|_{\theta=t}
 =\frac{1+r^2+2\re (\zeta A+\bar\zeta^2\bar B/\zeta)}{1-r^2}
 \ge\frac{1+r^2-6r}{1-r^2},
\]
since \(|A|\le5/2\) and \(|B|\le1/2\).
The right side is nonnegative for \(0<r\le3-\sqrt8\).

For completeness, the tangent of the positively oriented regular
Jordan curve \(f(r\T)\) makes one full turn. This also follows by
continuously decreasing the radius to zero, since the tangent divided
by the radius then tends uniformly to that of a positively oriented
ellipse. If the angle is nondecreasing, the signed distance to any
fixed tangent line, measured to the left starting at the point of
tangency, first increases and then decreases to zero, allowing
constant intervals. Hence, every tangent is a supporting line.
The curve is contained in the boundary of its convex hull and, being
a Jordan curve, equals that boundary. Its interior is convex.

For \(\mathcal{K}\) at \(\zeta=-r\) we have \(A=5/2\) by \eqref{eq8c}.
Also \(B=1/2\), since \(h_{\mathcal{K}}'(-r)>0\) and \(\omega(z)=z\).
The lower estimate for the angle derivative is then an equality.
For \(3-\sqrt8<r<1\) it is negative, which is impossible for a
positively oriented smooth boundary of a convex domain.
\end{proof}

\section*{Declarations}

\noindent\textbf{Acknowledgement.} The author thanks Professor Jian-Feng Zhu
for his helpful comments and suggestions on this paper.


\medskip
\noindent\textbf{Use of generative AI.}
The author used OpenAI (GPT 6.3) to develop alternative proofs,
derive and check identities, check references, revise the exposition
and prepare the \LaTeX{} source. The author takes full responsibility
for the content of this paper.

\end{document}